\documentclass[11pt]{article}
\usepackage{todonotes}
\usepackage{a4wide}
\usepackage{booktabs}
\usepackage{hyperref}
\usepackage{amssymb,graphicx, color,colordvi, rotating,amsmath,amsfonts}
\usepackage{amsthm} %
\usepackage[ruled]{algorithm}
\usepackage{algpseudocode} 

\usepackage{bm}
\usepackage{subcaption}

\usepackage{multirow}
\usepackage[numbers]{natbib}
\newcommand{\IR}{{\mathbb{R}}}

\newtheorem{lemma}{Lemma}[section]
\newtheorem{proposition}{Proposition}[section]
\newtheorem{theorem}{Theorem}[section]
\newtheorem{ass}{Assumption}
\newtheorem{corollary}{Corollary}

\theoremstyle{remark} 
\theoremstyle{}

\def\argmin{\mathop{\rm argmin }}

\newcommand{\RNys}{{RNys }}
\newcommand{\RNysfull}{{randomized Nystr\"om }}
\newcommand{\name}{RIDLB}
\newcommand{\namei}{IDLB}
\newcommand{\Nys}{Nystr\"om}

\newcommand{\yy}{\hat y}

\newcommand\PK[1]{\textcolor{violet}{#1}}

\title{A Regularized Inexact Dual Barrier Method for Sparse Semidefinite Programming with Sketching-Based Preconditioning}
\author{Stefania Bellavia\footnotemark[1] \footnotemark[3] \footnotemark[4]\and Pinki Khatun\footnotemark[1] \footnotemark[2]\and
Greta Malaspina\footnotemark[1] \footnotemark[3]  \footnotemark[4] \and Margherita Porcelli\footnotemark[1] \footnotemark[3] \footnotemark[4] \footnotemark[5]}
\date{\today}

\begin{document}
\maketitle

\begin{abstract}
We present a regularized inexact dual logarithmic barrier framework for large-scale semidefinite programming with sparse dual matrices. Operating in the dual space, the method avoids forming dense primal matrices until the last iteration. The regularization is exploited twice: it makes the barrier subproblems strongly convex, so that convergence is established under weaker assumptions than for the unregularized method, and it adds a positive shift to the ill-conditioned Newton systems, which allows us to solve them by a Randomized Nyström preconditioned Conjugate Gradient method (RNys-PCG). We prove convergence of the method and derive probabilistic bounds on the number of RNys-PCG iterations. Numerical experiments on maximum cut and matrix completion problems show substantial speedups over traditional preconditioning techniques.
\end{abstract}
\textbf{Keywords:} Semidefinite programming, randomized Nystr\"om approximation, interior point methods, preconditioners
\footnotetext[1]{
		Dipartimento di Ingegneria Industriale, Università degli Studi di Firenze, Viale Morgagni 40/44, 50134 Firenze, Italia,
        {\tt \{stefania.bellavia,greta.malaspina,margherita.porcelli\}@unifi.it}. }
\footnotetext[2]{Institute for Mathematics,
University of Potsdam, {\tt pinki.khatun@uni-potsdam.de}.}
\footnotetext[3]{Members of the INdAM Research Group GNCS.}
\footnotetext[4]{Members of the SIMAI-OPTIMA Activity Group.}
\footnotetext[5]{ISTI--CNR, Via Moruzzi 1, Pisa, Italia.}

\section{Introduction}
Semidefinite programming (SDP) is an important class of convex optimization problems with many applications in control theory, combinatorial optimization, machine learning, and engineering \cite{deKlerk, todd2001semidefinite, Boydsurvey96}. Over the past two decades, interior-point methods (IPMs) have been widely used to solve SDPs, mainly due to their theoretical guarantees and low worst-case iteration complexity \cite{bellavia2019inexact, huang2022solving, todd2001semidefinite}, although their cost per iteration limits their applicability to large-scale problems. IPMs specifically designed for solving low-rank SDPs, i.e.\ SDPs whose solution is expected to have low rank, are given in \cite{bellavia2021relaxed, chiu2024well, ding2025new_lowrank_SDP, Habibi01112024_lowrank_SDP, leijenhorst2024solving,  zhang2017modified_lowrank_SDP}. Besides IPMs, other effective algorithms have been developed for large-scale problems, such as bundle methods \cite{HelmbergRendl}, augmented Lagrangian methods \cite{ZhaoSunToh}, and modified barrier methods \cite{KocvaraStingl}.

In this paper, we consider the standard primal SDP problem
\begin{equation}\label{sdp_primal}
\begin{array}{ll}
\min & C \bullet X \\
\text{s.t.} & X \succeq 0, \quad A_i \bullet X = b_i, \quad i=1,\ldots,m,
\end{array}
\end{equation}
where $A_1, \ldots, A_m, C \in \mathbb{S}\mathbb{R}^{n\times n}$ are given matrices, $b \in \mathbb{R}^m$ is a given vector, and $X \in \mathbb{S}\mathbb{R}^{n\times n}$ is the unknown primal matrix. Here, $\mathbb{S}\mathbb{R}^{n\times n}$ denotes the set of real symmetric matrices, and $C \bullet X = \mathrm{tr}(C^T X)$ is the standard inner product. The dual SDP problem is
\begin{equation}\label{sdp_dual}
\begin{array}{ll}
\max & b^{T}y \\
\text{s.t.} & \displaystyle \sum_{i=1}^{m} y_i A_i + S = C, \\
& S \succeq 0,
\end{array}
\end{equation}
where $y \in \mathbb{R}^{m}$ is the vector of dual variables and $S \in \mathbb{S}\mathbb{R}^{n\times n}$ is the dual slack matrix. Throughout the paper, the matrices $A_1,\ldots,A_m$ are assumed to be linearly independent.

We focus on large-scale SDP problems where the dual matrix $S$ is sparse. Sparse dual matrices appear naturally when the constraint matrices $A_i$ and the cost matrix $C$ are sparse \cite{Fukuda2001}. Typical examples include SDP relaxations of the maximum cut problem \cite{todd2001semidefinite} and matrix completion problems \cite{CandesRecht2009}. In this work, we specifically exploit the sparsity of $S$ using a dual approach that allows us to store and work only with $(y, S)$ without constructing the primal matrix $X$ until the last iteration, since $X$ can be dense and require too much memory in large-scale applications.

To exploit this dual sparsity, several dual IPM approaches have been proposed in the literature \cite{bellavia2019inexact, benson2000, choiye, TohKojima2002}. Among these, Bellavia et al.\ \cite{bellavia2019inexact} investigated an inexact dual logarithmic barrier method for large-scale SDPs. The algorithm employs inexact Newton iterations in the dual space, solving the linear subproblems via the Conjugate Gradient (CG) method applied to the Schur complement of the reduced KKT system. The overall procedure is particularly attractive when the matrices $A_i$ are low-rank. It employs a partial Cholesky (PC) preconditioner \cite{bellavia2013matrix} and the entire scheme can be run in a matrix-free fashion.

As is well known in the literature, solving a system with the dense and ill-conditioned Schur complement matrix represents the main bottleneck in large-scale IPMs. Besides preconditioned iterative methods, which are standard for this task, see e.g.\ \cite{bellavia2019inexact,bellavia2021relaxed,  bergamaschi2021_IP_PMM, chai2007preconditioning_IPM, gondzio2022general_IPM, liu2025preconditioned_IPM}, regularization techniques have been integrated into IPMs to restore numerical stability and improve the conditioning of the linear systems for both QP and SDP problems (see, for example, \cite{cipolla2023proximal_PM, cipolla2025proximal_SDP, cipolla2024regularized_IPM, dehghani2017primal, friedlander2012primal_REG, primal_dual_reg, IP_PPM_QP, pougkakiotis2022interior}).

We propose a regularized dual IPM framework tailored for sparse SDPs
that extends the work in \cite{bellavia2019inexact}.
The regularization has a twofold benefit. First, it makes the barrier subproblems strongly convex, so that
convergence results can be established under weaker assumptions than those in \cite{bellavia2019inexact}. Second, it adds a positive shift to the Schur complement matrix, which is exactly what the \Nys\ preconditioner requires \cite{chu2026randomized,frangella2023randomized}.

Indeed this second benefit is particularly relevant because randomized preconditioning offers a promising route to scalability, since it
constructs low-rank approximations of large coefficient matrices from
matrix--vector products alone, as in the randomized \Nys\ preconditioner of \cite{frangella2023randomized}. Sketching-based preconditioners have been
developed for the linear systems arising in IPMs for linear and convex
quadratic programming \citep{chowdhury2023faster}, and, more recently,
\citet{chu2026randomized} proposed a randomized Nystr\"om
preconditioned regularized IPM for convex quadratic programming, reporting
substantial gains in both time and memory. 

\subsection*{Contributions}
The main contributions of this paper are summarized as follows.
\begin{itemize}
   \item A regularized variant of the inexact dual logarithmic barrier framework given in \cite{bellavia2019inexact}, named \name{}, is developed, which operates entirely in the dual space avoiding any operations which could involve the primal variable (X) (which could  be dense). The matrix $X$
is formed only at the last outer iteration, thereby reducing the memory requirements of the method.
\item The method employs inexact Newton search directions whose computation requires solving the resulting regularized normal equations inexactly, with an accuracy that increases along the inner iterations; this can be performed using the preconditioned CG method.
\item We show that the \RNysfull (RN) preconditioner can be used to precondition the regularized normal equations and efficiently compute the Newton search directions by the
{\RNys preconditioned conjugate gradient} (RNys-PCG) method. This leads to the  \RNys 
preconditioned regularized inexact dual logarithmic barrier (\name{}-RNys) algorithm. To our knowledge, this is the first
combination of \RNys preconditioning with an inexact interior point framework for large-scale sparse SDPs.
  \item We analyze the convergence of the proposed \name{} algorithm: we bound the number of inexact Newton iterations performed at each outer iteration and show that the primal infeasibility and the duality gap go to zero as the barrier and regularization parameters go to zero, provided that the sequence of dual iterates is bounded. We further derive a bound on the expected total number of RNys-PCG iterations and show that, with high probability, the number of RNys-PCG iterations needed to meet the inexact Newton residual criterion is bounded at every Newton iteration of the method.
    \item We demonstrate the effectiveness of the proposed \name{}-RNys method through numerical experiments on large-scale SDP problems, including maximum cut and matrix completion problems, the latter also on a real-world dataset, in comparison with \name{} combined with the PC preconditioner (\name{}-PC) and with the method of \cite{bellavia2019inexact}. The obtained results show that the use of the randomized preconditioner reduces the overall computational cost of the procedure.
\end{itemize}

The remainder of this paper is organized as follows. 
Section \ref{sec:\name{}} presents the proposed regularized inexact dual logarithmic barrier method, derives the Newton system arising at each iteration and analyzes its convergence behaviour. Section \ref{sec:RNys-\name{}} develops the \RNys preconditioner and the corresponding PCG procedure and bounds the number of RNys-PCG iterations both in expectation and with high probability. Section \ref{sec:numerical} reports numerical experiments and compares \name{}-RNys and \name{}-PC with the method given in \cite{bellavia2019inexact}
in terms of primal feasibility, computational time, iteration counts, residuals, and solution accuracy.
Finally, Section \ref{sec:conclusion} concludes the paper.

\subsection*{Notation}\label{sec:notation}
Throughout the paper, $\mathbb{SR}^{n\times n}$ denotes the set of real symmetric $n\times n$
matrices, and $\succ$ ($\succeq$) indicates that a symmetric matrix is positive definite
(semidefinite). We denote by $\|\cdot\|_2$ the Euclidean norm of vectors and the induced
(spectral) norm of matrices, by $\mathrm{tr}(A)$ the trace of $A$, by
$A\bullet B:=\mathrm{tr}(A^TB)$ the inner product of two matrices of compatible dimensions,
and by $\|A\|_F:=(A\bullet A)^{1/2}$ the Frobenius norm. For $A,B\in\mathbb{R}^{n\times n}$,
$A\odot B$ is the linear operator on $\mathbb{R}^{n\times n}$ defined by $(A\odot B)X:=AXB$,
and $\otimes$ denotes the Kronecker product. The operator
$\mathcal{A}:\mathbb{SR}^{n\times n}\to\mathbb{R}^m$ and its adjoint are
$\mathcal{A}(X)=(A_i\bullet X)_{i=1}^m$ and $\mathcal{A}^Tv=\sum_{i=1}^m v_iA_i$. Setting
$\bm{A}^T=[\mathrm{vec}(A_1),\dots,\mathrm{vec}(A_m)]\in\mathbb{R}^{n^2\times m}$, we have
$\mathcal{A}(X)=\bm{A}\,\mathrm{vec}(X)$ and $\mathcal{A}^Tv=\mathrm{mat}(\bm{A}^Tv)$,
where $\mathrm{mat}(\cdot)$ is the inverse of $\mathrm{vec}(\cdot)$.

\section{The Regularized Inexact Dual Logarithmic Barrier Method}\label{sec:\name{}}
In this section, we develop a regularized dual logarithmic barrier method for solving the dual SDP (\ref{sdp_dual}). Our approach builds on the long-step dual logarithmic barrier framework (see \citet{bellavia2019inexact,deKlerk}), with a regularization term incorporated 
to improve the convergence properties of the method in \citet{bellavia2019inexact} and  to allow the use of innovative randomized preconditioners (see section \ref{sec:RNys-\name{}}).

Let us consider {a generic iteration $k$ of our procedure} and the following regularized dual logarithmic  barrier problem parametrized by the barrier weight $\mu_{k}>0$ and regularization parameter $\delta_{k}>0$
\begin{equation}\label{barrier}
\begin{array}{ll}
\max & b^Ty + \mu_{k}\ln(\mathrm{det}(S)) -\frac{\delta_{k}}{2} \|y- \yy_{k} \|_2^2,\\
\mbox{s.t. } & {\cal A}^T y+S=C,
\end{array}
\end{equation}
where the reference point  $\yy_{k}\in\mathbb{R}^m$ is commonly set as the current approximation $y_k$, see e.g. \cite{cipolla2024regularized_IPM,dehghani2017primal}.
Letting $X=\mu_{k} S^{-1}\succ 0$, the first-order optimality 
conditions for this problem are given by
\begin{equation}\label{F_mu}
F_{\mu_{k}, \delta_{k}}(X,y,S)=  \left (\begin{array}{c}
{\cal A}^T y+S-C\\
 {\cal A} (X) - b +\delta_{k} (y-\yy_{k})\\
X-\mu_{k} S^{-1}
\end{array}
\right )=0.
\end{equation}
 
The overall regularized inexact dual logarithmic barrier (\name) algorithm is described in Algorithm \ref{dual_algo} where $k$ denotes the $k$th outer IP iteration. 
At each outer IP iteration, the barrier weight and the regularization parameter are progressively reduced by fixed factors of $\sigma \in (0,1)$ and $\nu \in (0,1)$, respectively. 
It is worth noting that Algorithm \name{} needs only a 
dual feasible pair $(y,S)$.  An initial primal variable is not required and the primal variable is computed explicitly only at the final iteration, when the barrier parameter reaches the prescribed tolerance, i.e., \(\mu_k \le \epsilon\).

The main computational component of Algorithm \name{} consists of computing an approximate solution of  the nonlinear system \eqref{F_mu} at Line~\ref{incall}. This step is described in detail in Algorithm~\ref{Newton_algo}, where  given input parameters $\mu_{k}, \delta_{k}>0$ 
and a {strictly dual-feasible pair $(y_{k}, S_{k})$}, damped Newton steps for the nonlinear system \eqref{F_mu}
are computed in such a way that the dual variable $S$ remains positive definite throughout the iterations. Note that, 
Algorithm~\ref{Newton_algo} is invoked at Line~\ref{incall} of Algorithm \name{} with input  variables given by the current dual feasible-pair $(y_k,S_k)$ and the current values $\mu_k$, $\delta_k$ and $\tau_k$. In Line~\ref{line_init} of Algorithm~\ref{Newton_algo}, the reference point $\yy_{k}$ is then set as the current $y_k$ approximation.

Letting \((X_{k,\ell}, y_{k,\ell}, S_{k,\ell})\) denote the current Newton (inner) 
dual feasible iterate, 
let us now describe how 
the Newton direction \((\Delta y_{k,\ell}, \Delta S_{k,\ell})\) is obtained in our framework. First note that the classical Newton
linear system for the problem
\eqref{F_mu} is given by
\begin{equation}\label{full_system}
\begin{bmatrix}
0 & \mathcal{A}^T & I \\
\mathcal{A} & \delta_{k} I & 0 \\
I & 0 & \mu_{k} \big( S_{k,\ell}^{-1} \odot S_{k,\ell}^{-1} \big)
\end{bmatrix}
\begin{bmatrix}
\Delta X_{k,\ell} \\
\Delta y_{k,\ell} \\
\Delta S_{k,\ell}
\end{bmatrix}
=
-
\begin{bmatrix}
0 \\
\mathcal{A}(X_{k,\ell})-b+ \delta_{k} (y_{k,\ell} -\yy_{k}) \\
X_{k,\ell} - \mu_{k} S_{k,\ell}^{-1}
\end{bmatrix}.
\end{equation}
Exploiting the structure of 
the third equation in \eqref{full_system}, we obtain
\begin{equation}\label{deltaX}
    \Delta X_{k,\ell}= -\mu_{k} (S_{k,\ell}^{-1} \Delta S_{k,\ell} S_{k,\ell}^{-1}) -(X_{k,\ell} - \mu_{k} S_{k,\ell}^{-1}),
\end{equation}
where we have used $ (S_{k,\ell}^{-1} \odot S_{k,\ell}^{-1} ) \Delta S_{k,\ell} = (S_{k,\ell}^{-1} \Delta S_{k,\ell} S_{k,\ell}^{-1}).$
 From the first equation in \eqref{full_system}, we immediately obtain
\begin{equation}\label{deltaS}
    \Delta S_{k,\ell} = -\mathcal{A}^T \Delta y_{k,\ell}.
\end{equation}
Substituting \eqref{deltaS} together with \eqref{deltaX} into the second equation of \eqref{full_system}, we derive
\begin{equation}\label{deltay1}
    (\mu_{k} M_{k,\ell} + \delta_{k} I)\,\Delta y_{k,\ell} 
    = \mathcal{A}(X_{k,\ell} - \mu_{k} S_{k,\ell}^{-1}) -(\mathcal{A}(X_{k,\ell})-b)- \delta_{k} (y_{k,\ell} - \yy_{k}),
\end{equation}
where
\begin{equation}\label{eq:defM}
    M_{k,\ell} := \bm{A}(S_{k,\ell}^{-1} \otimes S_{k,\ell}^{-1} ) \bm{A}^T \in\mathbb{S}\mathbb{R}^{m\times m}. 
\end{equation}

Dividing both sides of \eqref{deltay1} by $\mu_{k}$ and introducing $\rho_{k} = \frac{\delta_{k}}{\mu_{k}}$, the Newton system \eqref{full_system} can be written in the reduced form
\begin{align}\label{normeq1}
    (M_{k,\ell} + \rho_{k} I)\,\Delta y_{k,\ell} 
    &= \frac{1}{\mu_{k}} b - \mathcal{A}(S_{k,\ell}^{-1}) - \rho_{k} (y_{k,\ell} - \yy_{k}), \\ \label{normeq2}
    \Delta S_{k,\ell} 
    &= -\mathcal{A}^T \Delta y_{k,\ell}, \\
    \Delta X_{k,\ell} 
    &= -\mu_{k}\, S_{k,\ell}^{-1} \Delta S_{k,\ell} S_{k,\ell}^{-1} - (X_{k,\ell} - \mu_{k} S_{k,\ell}^{-1}).
\end{align}

In our inexact framework, we solve the regularized Schur complement system (\ref{normeq1}) inexactly
at Line \ref{startdeltay} of Algorithm ~\ref{Newton_algo}. 
Being  $\vartheta_{k,\ell}\in(0,\vartheta_{\max}]$, with $\vartheta_{\max}<1$, the so-called forcing term, we compute
$\Delta y_{k,\ell}$ satisfying
\begin{equation} \label{linear_system}
    (M_{k,\ell} +\rho_{k} I) \Delta y_{k,\ell} = \frac{1}{\mu_{k}} b- {\cal{A}}(S^{-1}_{k,\ell}) -\rho_{k} (y_{k,\ell} - \yy_{k})+ r_{k,\ell}
\end{equation}
with a residual $r_{k,\ell}$ such that 
\begin{equation}\label{res_bound}
\|r_{k,\ell} \|_2\le \vartheta_{k,\ell} \left  \| \frac{1}{\mu_{k}} b- {\cal{A}} (S_{k,\ell} ^{-1}) -\rho_{k} (y_{k,\ell} - \yy_{k})\right \|_2.
\end{equation} 
We underline that the inexact step $\Delta y_{k,\ell}$  can be computed by using the PCG method.

{Then  $\Delta S_{k,\ell}$ is updated from (\ref{normeq2}). 
 Lines \ref{ls1}--\ref{spdwhilefine} } are performed to ensure that the dual variable \(S_{k,\ell}\) remains positive definite throughout the Newton iterations.
The subsequently damped  iterates are given by $y_{k,\ell+1} = y_{k,\ell} + \alpha_{k,\ell} \Delta y_{k,\ell}$ and $S_{k,\ell+1} = S_{k,\ell} + \alpha_{k,\ell} \Delta S_{k,\ell}.$

Following \cite{bellavia2019inexact}, in Line \ref{comp_delta} of Algorithm~\ref{Newton_algo} we update the
``inexact''  centrality measure $\delta(S_{k,\ell},\mu_{k})$
defined as 
\begin{equation}\label{delta_kl}
  \delta(S_{k,\ell},\mu_{k}) := \left \|S_{k,\ell}^{-1/2}\, \Delta S_{k,\ell} S_{k,\ell}^{-1/2}\right \|_F.
 \end{equation}

The inner $\ell$-iterations are continued until the centrality measure $\delta(S_{k,\ell}, \mu_{k})$ falls below a prescribed tolerance $\tau_{k}$ (Line \ref{stopcenter}) and the norm of the right-hand side of the linear system $\xi_{k,\ell}$ falls below $\kappa_g \tau_{k}$, where $\kappa_g$ is a positive, large, constant.
We will show  in the next section that this latter stopping criterion is needed to ensure that eventually the primal feasibility is recovered.
When both criteria are satisfied, a last full Newton step is taken before returning; the updated matrix is positive definite since $\delta(S_{k,\ell},\mu_{k})\le\tau_{k}<1$ (see section \ref{eq:convRIDLB}).
 Subsequently, the parameters $\mu_k$  and $\delta_k$ are decreased in the outer iteration (Algorithm \ref{dual_algo}) and
the nonlinear system \eqref{F_mu} is approximately solved again.

\begin{algorithm}
\caption{The Regularized Inexact Dual-Logarithmic Barrier (\name{}) Algorithm }\label{dual_algo}
\begin{algorithmic}[1]
\Require Dual feasible pair $(y,S)$  ($S$ positive definite), $\mu >0$, $\delta>0,$
$\epsilon>0$, $\sigma, \nu \in (0,1)$.
\Ensure Approximation of the Primal-Dual solution $(X,y,S)$.
\State $y_0 \gets y$, $S_0 \gets S$, $\mu_0 \gets \mu$ and $\delta_0 \gets \delta$.
\For{$k = 0,1, \dots $}
\State Choose $\tau_k\in (0,1)$.
\State $(y_{k+1},S_{k+1}, \overline{\Delta S}_{k}) \gets$ 
       \Call{Inexact\_Newton}{$y_k, S_k,\mu_k, \delta_k, \tau_k$} \label{incall}
\If{$\mu_k\le\epsilon$}
\State $\bar S_{k}\gets S_{k+1}-\overline{\Delta S}_{k}$
\State $X_{k+1}=X(\bar S_{k},\mu_k)=\mu_k\big(\bar S_{k}^{-1}-\bar S_{k}^{-1}\,\overline{\Delta S}_{k}\,\bar S_{k}^{-1}\big)$
\State \textbf{return} $X \gets X_{k+1}$, $y \gets y_{k+1}$ and $S \gets S_{k+1}$.
\EndIf
\State $\mu_{k+1} \gets \sigma \mu_k$.  \label{mukalgo}
\State $\delta_{k+1} \gets \nu \delta_k$.  \label{deltakalgo}
\EndFor
\end{algorithmic}
\end{algorithm}

\begin{algorithm}
\caption{The  Inexact-Newton Algorithm}
\label{Newton_algo}
\begin{algorithmic}[1]
\Require Dual feasible pair $(y_{k},S_{k})$ with $S_{k}\succ0$, $\mu_{k}>0$,
$\delta_{k}>0$, and $\tau_{k}\in(0,1)$.
\Statex Let $\kappa_g>1$ and $\vartheta_{\max}\in(0,1)$ be given.
\Ensure New dual feasible pair $(y_{k+1},S_{k+1})$, and the last computed dual Newton step $\overline{\Delta S}_{k}$.

\Procedure{Inexact\_Newton}{$y_{k},S_{k},\mu_{k},\delta_{k},\tau_{k}$} 
    \State $S_{k,0}\gets S_{k}$, $y_{k,0}\gets y_{k}$, $\yy_{k}\gets y_{k}$, $\ell\gets0$, $\rho_{k}\gets\delta_{k}/\mu_{k}$,
    and $is\_centered\gets0$.\label{line_init} 
    \While{$is\_centered=0$}
        \State Compute
        \begin{equation}\label{ed:defxi}
        \xi_{k,\ell}\gets
        \frac{1}{\mu_{k}}b-\mathcal A(S_{k,\ell}^{-1})
        -\rho_{k}(y_{k,\ell}-\yy_{k}).    
        \end{equation}
                    \State Choose $\vartheta_{k,\ell}\in(0,\vartheta_{\max}]$.
        \State  Compute an inexact solution $\Delta y_{k,\ell}$ of \label{startdeltay}
        \begin{equation}\label{Newton-system}
        (M_{k,\ell}+\rho_{k} I)\Delta y=\xi_{k,\ell},
        \end{equation}
      \State  such that the residual\label{deltay_inizio}
        $ r_{k,\ell}=(M_{k,\ell}+\rho_{k} I)\Delta y_{k,\ell}-\xi_{k,\ell}
        $ satisfies \label{inexact_sys}    
        \begin{equation}\label{alg:res_bound}
            \|r_{k,\ell}\|_2\leq
        \vartheta_{k,\ell}\|\xi_{k,\ell}\|_2.
        \end{equation}         \label{deltay_fine}
        \State $\Delta S_{k,\ell}\gets-\mathcal A^T(\Delta y_{k,\ell})$.
        \label{algodeltaS} 
        \State Compute
        \[
        \delta(S_{k,\ell},\mu_{k})\gets
        \left\|S_{k,\ell}^{-1/2}\Delta S_{k,\ell}
        S_{k,\ell}^{-1/2}\right\|_F.
        \]\label{comp_delta}
        \If{$\delta(S_{k,\ell},\mu_{k})\leq\tau_{k}$ and $\|\xi_{k,\ell}\|\le \kappa_g \tau_{k}$ }\label{stopcenter}
            \State $y_{k,\ell+1}\gets y_{k,\ell}+\Delta y_{k,\ell}$ and $S_{k,\ell+1}\gets S_{k,\ell}+\Delta S_{k,\ell}$.
            \State $is\_centered\gets1$.
        \Else
            \State $\alpha_{k,\ell}\gets1$. \label{ls1}
             \While{$S_{k,\ell}+\alpha_{k,\ell}\Delta S_{k,\ell}$ is not positive definite} 
            \State $\alpha_{k,\ell}\gets\alpha_{k,\ell}/2$.
        \EndWhile \label{spdwhilefine} 
        \State $y_{k,\ell+1}\gets y_{k,\ell}+\alpha_{k,\ell}\Delta y_{k,\ell}$ and
        $S_{k,\ell+1}\gets S_{k,\ell}+\alpha_{k,\ell}\Delta S_{k,\ell}$.
         \State $\ell\gets\ell+1$.
        \EndIf
        \EndWhile
  \State \Return  $y_{k+1}\gets y_{k,\ell+1}$, $S_{k+1}\gets S_{k,\ell+1}$, $\overline{\Delta S}_{k} \gets \Delta S_{k,\ell}$.
\EndProcedure
\end{algorithmic}
\end{algorithm}

The following result  shows that 
$$
 \delta(S_{k,\ell},\mu_k) =   \left \|\frac{S_{k,\ell}^{1/2}\, X(S_{k,\ell},\mu_k)\, S_{k,\ell}^{1/2}}{\mu_k}-I\right \|_F, 
$$
where
$X(S_{k,\ell},\mu_{k})$ is defined by
\begin{equation}\label{defX}
 X(S_{k,\ell},\mu_k)= \argmin_{X} \left \{ \left \|\frac{S_{k,\ell}^{1/2}\, X
\, S_{k,\ell}^{1/2}}{\mu_k} - I\right \|^2_F: 
{\cal{A}}(X) = b + \mu_k r_{k,\ell}-\delta_k (y_{k,\ell} - \yy_k + \Delta y_{k,\ell}) \right \}.
\end{equation}
 As a consequence, the presence of the regularization term and/or of the inexact step $\Delta y_{k,\ell}$ results in loss of primal feasibility.
\begin{proposition} \label{prop:cent}
Let $ X(S_{k,\ell},\mu_k)$ be defined as in~\eqref{defX}. Then, for each $\ell \ge 0$,  the following relations hold
\begin{align}\label{defXnew}
 X(S_{k,\ell},\mu_k) = \mu_k \left( S_{k,\ell}^{-1} - S_{k,\ell}^{-1} \Delta S_{k,\ell} \, S_{k,\ell}^{-1} \right)
\end{align}
and
\begin{align}\label{centrality}
    \left\| S_{k,\ell}^{-1/2} \Delta S_{k,\ell} \, S_{k,\ell}^{-1/2} \right\|_F = \left\| \frac{S_{k,\ell}^{1/2} X(S_{k,\ell},\mu_k)\, S_{k,\ell}^{1/2}}{\mu_k}- I\right\|_F.
\end{align}
Further, we have \[\mathcal{A}( X(S_{k,\ell},\mu_k)) = b +\mu_k r_{k,\ell} -\delta_k (y_{k,\ell} - \yy_k + \Delta y_{k,\ell}) .\]
\end{proposition}
\begin{proof}

By computing the KKT conditions for \eqref{defX}, we obtain
\begin{align}\label{Prop1:eq1}
S_{k,\ell}\left(\frac{X S_{k,\ell}}{\mu_k}-I\right)-\mathcal{A}^T w_{k,\ell} &=0, \\\label{Prop1:eq2}
\mathcal{A}(X)-(b+\mu_k r_{k,\ell})+\delta_k (y_{k,\ell}-\yy_k+\Delta y_{k,\ell})&=0,
\end{align}
where $w_{k,\ell}$ denotes the Lagrange multiplier of the equality constraints, rescaled so as to absorb the factor $2/\mu_k$ coming from the gradient of the squared Frobenius norm.
The second condition can be written componentwise as
\begin{align}\label{Prop1:eq3}
\mathrm{tr}(A_jX)-b_j{}-{}\mu_k (r_{k,\ell})_j+\delta_k (y_{k,\ell}-\yy_k+\Delta y_{k,\ell})_j=0,
\qquad j=1,\dots,m .
\end{align}
Next, from the first KKT condition, multiplying by $S_{k,\ell}^{-1}$ on both sides gives
\[
\frac{X}{\mu_k}-S_{k,\ell}^{-1}
=
\sum_{i=1}^m (w_{k,\ell})_i\, S_{k,\ell}^{-1}A_iS_{k,\ell}^{-1}.
\]
Taking the inner product with $A_j$ yields
\[
\frac{1}{\mu_k}\mathrm{tr}(A_jX)-\mathrm{tr}(A_jS_{k,\ell}^{-1})
=
\sum_{i=1}^m (w_{k,\ell})_i\,\mathrm{tr}(A_jS_{k,\ell}^{-1}A_iS_{k,\ell}^{-1}).
\]
Substituting \eqref{Prop1:eq3} into the above relation, we obtain for each
$j=1,\dots,m$,
\begin{align*}
\frac{1}{\mu_k}\Bigl(b_j{}+{}\mu_k(r_{k,\ell})_j-\delta_k (y_{k,\ell}-\yy_k+\Delta y_{k,\ell})_j\Bigr)
-\mathrm{tr}(A_jS_{k,\ell}^{-1})
=
\sum_{i=1}^m (w_{k,\ell})_i\,\mathrm{tr}(A_jS_{k,\ell}^{-1}A_iS_{k,\ell}^{-1}).
\end{align*}
Equivalently,
\begin{align*}
\frac{b_j}{\mu_k}{}+{}(r_{k,\ell})_j-\frac{\delta_k}{\mu_k}(y_{k,\ell}-\yy_k+\Delta y_{k,\ell})_j
-\mathrm{tr}(A_jS_{k,\ell}^{-1})
=
\sum_{i=1}^m (w_{k,\ell})_i\,\mathrm{tr}(A_jS_{k,\ell}^{-1}A_iS_{k,\ell}^{-1}).
\end{align*}
Collecting these $m$ equations in vector form gives
\begin{align}\label{eq:q}
M_{k,\ell}w_{k,\ell}+\rho_k \Delta y_{k,\ell}
=
\frac{b}{\mu_k}+r_{k,\ell}-\rho_k (y_{k,\ell}-\yy_k)-\mathcal{A}(S_{k,\ell}^{-1}).
\end{align}
On the other hand, the inexact Newton step satisfies (\ref{linear_system}), then
\eqref{eq:q} yields 
\[
M_{k,\ell}w_{k,\ell}+\rho_k \Delta y_{k,\ell}
=
M_{k,\ell}\Delta y_{k,\ell}+\rho_k \Delta y_{k,\ell}.
\]
Hence,
\[
M_{k,\ell}(w_{k,\ell}-\Delta y_{k,\ell})=0,
\]
and since $M_{k,\ell}$ is nonsingular, we can conclude that $w_{k,\ell}=\Delta y_{k,\ell}.$

Since \(X\) solves \eqref{Prop1:eq1} using the identity (\ref{normeq2}) we get 
\[
 X(S_{k,\ell},\mu_k)
=
\mu_k\left(
S_{k,\ell}^{-1}-S_{k,\ell}^{-1}\Delta S_{k,\ell}\,S_{k,\ell}^{-1}
\right).
\]
Further, from \eqref{Prop1:eq2}, we get 
\[\mathcal{A}( X(S_{k,\ell},\mu_k))= (b+\mu_k r_{k,\ell}) -\delta_k (y_{k,\ell}-\yy_k+\Delta y_{k,\ell}).\]
Finally, the identity in \eqref{centrality} follows using \eqref{defXnew}.
\end{proof}

We observe that using the identity \eqref{defXnew} and definition of $\Delta X_{k,\ell}$ given in \eqref{deltaX}, we obtain \[ X(S_{k,\ell},\mu_k) = X_{k,\ell} +\Delta X_{k,\ell},\]
that is, $X(S_{k,\ell},\mu_k)$ is the primal iterate obtained from $X_{k,\ell}$ by taking a full primal Newton step.

\textbf{Dual feasibility:}
Let $(y_{k,\ell}, S_{k,\ell})$ satisfy the constraint
\(
\mathcal{A}^T y_{k,\ell} + S_{k,\ell} = C.
\)
Now consider the computed iterate
\(
\left(y_{k,\ell} + \alpha_{k,\ell} \Delta y_{k,\ell}, \; S_{k,\ell} + \alpha_{k,\ell} \Delta S_{k,\ell}\right).
\)
Using the definition of $\Delta S_{k,\ell}$ in Line \ref{algodeltaS} of Algorithm \ref{Newton_algo}, we obtain
\[
\mathcal{A}^T\left(y_{k,\ell} + \alpha_{k,\ell} \Delta y_{k,\ell}\right) + \left(S_{k,\ell} + \alpha_{k,\ell} \Delta S_{k,\ell}\right)= C.
\]
Hence, the updated iterate also satisfies the dual constraint, which proves that dual feasibility is preserved at every iteration.
In the next section we will show that conversely primal feasibility will be recovered for  $k\rightarrow +\infty$ provided that the sequence $\{y_k\}$ is bounded and the sequences $\mu_k$ and $\delta_k$ go to zero (see Corollary \ref{cor:primal}).

\subsection{Convergence analysis }\label{sec:conv}

In this subsection, we first investigate the convergence properties of Algorithm \ref{Newton_algo}, where $k$ is fixed, and then analyze the convergence of the main Algorithm \ref{dual_algo}. We first report a result on the positivity of the primal iterates that can be derived similarly to results in \cite{deKlerk} and  \cite{bellavia2019inexact}.
\begin{lemma}\label{Xsdp}
Let $S_{k,\ell} \succ 0$ and $ \delta(S_{k,\ell},\mu_k) < 1$. Then $X(S_{k,\ell},\mu_k) \succ 0$.
\end{lemma}

\begin{proof}
By \eqref{defXnew} we have
\[
X(S_{k,\ell},\mu_k)=\mu_k S_{k,\ell}^{-1/2}\big(I-S_{k,\ell}^{-1/2}\Delta S_{k,\ell} S_{k,\ell}^{-1/2}\big)S_{k,\ell}^{-1/2} .
\]
Since $\|S_{k,\ell}^{-1/2}\Delta S_{k,\ell} S_{k,\ell}^{-1/2}\|_2\le\delta(S_{k,\ell},\mu_k)<1$, the matrix in brackets is positive definite, and the thesis follows.
\end{proof}

\subsubsection{Convergence analysis of Algorithm \ref{Newton_algo}}\label{sec:conv_dual}
We observe that the computation of the Newton step $(\Delta y_{k,\ell}, \Delta S_{k,\ell})$ in Lines \ref{startdeltay}-\ref{algodeltaS} of Algorithm \ref{Newton_algo}
can be interpreted as an Inexact Newton step applied to the dual barrier problem \eqref{barrier}, that can be restated as
 $$
\min_{y\in\IR^m}\varphi_k(y) \qquad \mbox{ with} \qquad \varphi_k(y) = -\frac{1}{\mu_k}b^Ty - \\(ln\det(S(y)))+\frac12\rho_k\|y-\yy_k\|_{2}^2,$$ where $S(y) = C-\mathcal{A}^Ty$, and $\varphi_k$ is defined for $S(y)\succ0$. Indeed, the  fact that $\frac{dS(y)}{dy_i}= - A_i$ and the multidimensional chain rule yield
\begin{equation} \label{gradphi}
    \nabla \varphi_k(y_{k,\ell}) = -\xi_{k,\ell},\quad \quad \nabla^2\varphi_k(y_{k,\ell}) = M_{k,\ell}+\rho_k I,
    \end{equation}
    where $\xi_{k,\ell}$ is defined in (\ref{ed:defxi}).
Let us introduce the function $f_k(y) = \frac{1}{2}\|\nabla\varphi_k(y)\|_{2}^2$, and let us notice that $\nabla f_k(y) = \nabla^2\varphi_k(y)\nabla\varphi_k(y)$.
We now assume that once the search directions $\Delta y_{k,\ell}$ and $\Delta S_{k,\ell}$ have been computed, the stepsize $\alpha_{k,\ell}$ is selected according to the backtracking procedure described in Algorithm \ref{backtracking_algo} (that therefore substitutes Lines \ref{ls1}--\ref{spdwhilefine} of Algorithm \ref{Newton_algo}). In the analysis of Algorithm~\ref{Newton_algo}, $\{y_{k,\ell}\}$ denotes the sequence of iterates generated before the last full step, that is taken once the stopping criterion at Line~\ref{stopcenter} is satisfied.

\begin{algorithm}[h]
\caption{Backtracking strategy to enforce a decrease of $\|\nabla \varphi_{k}\|_{2}^2$ and positive definiteness of $S$}\label{backtracking_algo}
\begin{algorithmic}[1]
\State Let $c \in (0,1)$ be given and set $\alpha_{k,\ell} = 1$.
\While{$S_{k,\ell}+\alpha_{k,\ell} \Delta S_{k,\ell}$ is not positive definite}\label{spdwhileinizio2}
    \State $\alpha_{k,\ell}\gets\alpha_{k,\ell}/2$
\EndWhile \label{spdwhilefine2}
\While{$\|\nabla \varphi_{k}(y_{k,\ell}+\alpha_{k,\ell} \Delta y_{k,\ell})\|_{2}^2>(1-c\alpha_{k,\ell}(1-\vartheta_{k,\ell}))\|\nabla \varphi_{k}(y_{k,\ell})\|_{2}^2$} \label{gwhileinizio}
    \State $\alpha_{k,\ell}\gets\alpha_{k,\ell}/2$
\EndWhile   \label{gwhilefine}
\end{algorithmic}
\end{algorithm}

In the following the outer iteration $k$ is fixed, and the quantities depending on it carry the index $k$; the inner
iterates satisfy $y_{k,0}=y_{k}$, $S_{k,0}=S_{k}$ and $\yy_{k}=y_{k}$.

Let $\mathcal D=\{y\in\mathbb R^m : S(y)\succ0\}$ and let
$$M(y)=\bm{A}\big(S(y)^{-1}\otimes S(y)^{-1}\big)\bm{A}^T,$$ so that $\nabla^2\varphi_{k}(y)=M(y)+\rho_{k} I$
and $M_{k,\ell}=M(y_{k,\ell})$; the matrices $A_i$ are assumed linearly independent, hence $M(y)\succ0$ in $\mathcal D$.
By \eqref{gradphi}, \eqref{linear_system},   \eqref{res_bound} and \eqref{ed:defxi}, the inexact step satisfies
\begin{equation}\label{eq:newton_phi}
\nabla^2\varphi_{k}(y_{k,\ell})\Delta y_{k,\ell}=-\nabla\varphi_{k}(y_{k,\ell})+r_{k,\ell},
\qquad \|r_{k,\ell}\|\le\vartheta_{k,\ell}\|\nabla\varphi_{k}(y_{k,\ell})\|_2.
\end{equation}

Moreover, by using the definition of $\delta(S_{k,\ell},\mu_{k})$ given in \eqref{delta_kl}, the equality
$$\mathrm{vec}(\Delta S_{k,\ell})=\mathrm{vec}(\mathrm{mat}(-\bm{A}^T\Delta y_{k,\ell}))=-\bm{A}^T\Delta y_{k,\ell},$$
and the fact that for any three matrices $A,B,C$ it holds
$\mathrm{vec}(ABC)=(C^T\otimes A)\mathrm{vec}(B)$, yield
\begin{equation}\label{eq:delta_M}
\begin{aligned}
&\delta(S_{k,\ell},\mu_{k})^2 = \|S_{k,\ell}^{-1/2} \Delta S_{k,\ell} S_{k,\ell}^{-1/2}\|_F^2
= \mathrm{tr}(\Delta S_{k,\ell} S_{k,\ell}^{-1}\Delta S_{k,\ell} S_{k,\ell}^{-1})= \\
&\qquad \mathrm{vec}(\Delta S_{k,\ell})^T\mathrm{vec}(S_{k,\ell}^{-1}\Delta S_{k,\ell} S_{k,\ell}^{-1})
= \Delta y_{k,\ell}^T\bm{A}(S_{k,\ell}^{-1}\otimes S_{k,\ell}^{-1})\bm{A}^T \Delta y_{k,\ell} = \Delta y_{k,\ell}^TM_{k,\ell}\Delta y_{k,\ell} .
\end{aligned}
\end{equation}
Since $-\ln(\det S(y))$ is a standard self-concordant function \cite[\S 9.6]{boyd2004convex},  by
\cite[Theorem 5.1.7]{nesterov2018lectures}, for $s\ge0$ with $s\,\delta(S_{k,\ell},\mu_{k})<1$, it holds
\begin{equation}\label{eq:sandwich}
(1-s\,\delta(S_{k,\ell},\mu_{k}))^2M_{k,\ell}\preceq M(y_{k,\ell}+s\Delta y_{k,\ell})\preceq(1-s\,\delta(S_{k,\ell},\mu_{k}))^{-2}M_{k,\ell} .
\end{equation}

We now prove that the backtracking loop in Algorithm \ref{backtracking_algo} is well-defined.

\begin{lemma}\label{lemma:stepsize}
Let $\ell$ be any non-centered iteration of Algorithm~\ref{Newton_algo}, with $S_{k,\ell}\succ0$ and
$\vartheta_{k,\ell}\in(0,1)$. Let
\begin{equation}\label{eq:betaK}
\beta_{k,\ell}=\frac{\sqrt{\rho_{k}}}{(1+\vartheta_{k,\ell})\|\nabla\varphi_{k}(y_{k,\ell})\|_2},\qquad
\Theta_{k,\ell}=\frac{3\sqrt{\|M_{k,\ell}\|_2}\,(1+\vartheta_{k,\ell})^2}{\rho_{k}},
\end{equation}
\begin{equation}\label{eq:alphahat}
\hat\alpha_{k,\ell}=\min\Big\{1,\ \frac{\beta_{k,\ell}}{2},\ \frac{(1-c)(1-\vartheta_{k,\ell})}{\Theta_{k,\ell}\|\nabla\varphi_{k}(y_{k,\ell})\|_2}\Big\}.
\end{equation}
Then Algorithm~\ref{backtracking_algo}, applied to $(\Delta y_{k,\ell},\Delta S_{k,\ell})$, terminates  and returns a stepsize
$\alpha_{k,\ell}$ such that $S_{k,\ell}+\alpha_{k,\ell}\Delta S_{k,\ell}\succ0$ and
\begin{equation}\label{alphamin}
\alpha_{k,\ell}\ge\alpha_{\min,k,\ell}:=\frac{\hat\alpha_{k,\ell}}{2}.
\end{equation}
\end{lemma}

\begin{proof}
Since $S_{k,\ell}+\alpha\Delta S_{k,\ell}=S_{k,\ell}^{1/2}\big(I+\alpha S_{k,\ell}^{-1/2}\Delta S_{k,\ell} S_{k,\ell}^{-1/2}\big)S_{k,\ell}^{1/2}$
and $\|S_{k,\ell}^{-1/2}\Delta S_{k,\ell} S_{k,\ell}^{-1/2}\|_2 \le\delta(S_{k,\ell},\mu_{k})$, the matrix $S_{k,\ell}+\alpha\Delta S_{k,\ell}$
is positive definite whenever $\alpha\,\delta(S_{k,\ell},\mu_{k})<1$.

Moreover, since the iteration is non-centered, $\nabla\varphi_{k}(y_{k,\ell})\neq0$: otherwise \eqref{eq:newton_phi}
would give $\Delta y_{k,\ell}=0$, hence $\delta(S_{k,\ell},\mu_{k})=0$ and $\|\xi_{k,\ell}\|=0$, and the iteration would be
centered. From \eqref{eq:newton_phi} and $\nabla^2\varphi_{k}(y_{k,\ell})\succeq\rho_{k} I$ we have
$\|\Delta y_{k,\ell}\|\le(1+\vartheta_{k,\ell})\|\nabla\varphi_{k}(y_{k,\ell})\|_2/\rho_{k}$; hence, by \eqref{eq:delta_M},
\begin{equation}\label{eq:deltabound}
\begin{aligned}
\delta(S_{k,\ell},\mu_{k})^2&\le\Delta y_{k,\ell}^T\nabla^2\varphi_{k}(y_{k,\ell})\Delta y_{k,\ell}
\le\|\Delta y_{k,\ell}\|_2\,\|\nabla^2\varphi_{k}(y_{k,\ell})\Delta y_{k,\ell}\|_2\\
&\le\frac{(1+\vartheta_{k,\ell})^2\|\nabla\varphi_{k}(y_{k,\ell})\|_{2}^2}{\rho_{k}}{}=\frac1{\beta_{k,\ell}^2}.
\end{aligned}
\end{equation}
Therefore, every $\alpha<\beta_{k,\ell}$ ensures that $S_{k,\ell}+\alpha\Delta S_{k,\ell}$ is positive definite, and the loop starting at
Line~\ref{spdwhileinizio2} returns a value $\alpha^0_{k,\ell}\ge\min\{1,\beta_{k,\ell}/2\}$.

Now consider $\alpha\in[0,1]$ with $\alpha\le\beta_{k,\ell}/2$, so that
$\alpha\,\delta(S_{k,\ell},\mu_{k})\le\frac12$ by \eqref{eq:deltabound}. Using \eqref{eq:newton_phi},
\begin{equation}\label{eq:arm2}
\nabla\varphi_{k}(y_{k,\ell}+\alpha\Delta y_{k,\ell})=(1-\alpha)\nabla\varphi_{k}(y_{k,\ell})+\alpha r_{k,\ell}
+\int_0^{\alpha}\big(M(y_{k,\ell}+s\Delta y_{k,\ell})-M_{k,\ell}\big)\Delta y_{k,\ell}\,ds .
\end{equation}
Since $(1-t)^{-2}-1\le6t$ and $1-(1-t)^2\le6t$ for $t\in[0,\frac12]$,
\eqref{eq:sandwich} gives, for $s\in[0,\alpha]$,
\[
\big\|M_{k,\ell}^{-1/2}\big(M(y_{k,\ell}+s\Delta y_{k,\ell})-M_{k,\ell}\big)M_{k,\ell}^{-1/2}\big\|_{2}\le6\,s\,\delta(S_{k,\ell},\mu_{k}).
\]
Writing
\[
\big(M(y_{k,\ell}+s\Delta y_{k,\ell})-M_{k,\ell}\big)\Delta y_{k,\ell}
=M_{k,\ell}^{1/2}\Big[M_{k,\ell}^{-1/2}\big(M(y_{k,\ell}+s\Delta y_{k,\ell})-M_{k,\ell}\big)M_{k,\ell}^{-1/2}\Big]M_{k,\ell}^{1/2}\Delta y_{k,\ell}
\]
and using $\|M_{k,\ell}^{1/2}\|_2=\sqrt{\|M_{k,\ell}\|_2}$ and $\|M_{k,\ell}^{1/2}\Delta y_{k,\ell}\|_2=\delta(S_{k,\ell},\mu_{k})$,
see \eqref{eq:delta_M}, we obtain
\[
\big\|\big(M(y_{k,\ell}+s\Delta y_{k,\ell})-M_{k,\ell}\big)\Delta y_{k,\ell}\big\|_2\le6\sqrt{\|M_{k,\ell}\|_2}\,s\,\delta(S_{k,\ell},\mu_{k})^2 .
\]
Integrating and using \eqref{eq:deltabound} and \eqref{eq:betaK},
\[
\int_0^{\alpha}\big\|\big(M(y_{k,\ell}+s\Delta y_{k,\ell})-M_{k,\ell}\big)\Delta y_{k,\ell}\big\|_2\,ds
\le3\sqrt{\|M_{k,\ell}\|_2}\,\alpha^2\delta(S_{k,\ell},\mu_{k})^2\le \Theta_{k,\ell}\,\alpha^2\|\nabla\varphi_{k}(y_{k,\ell})\|_{2}^2 .
\]
Then, taking norms in \eqref{eq:arm2},
\[
\|\nabla\varphi_{k}(y_{k,\ell}+\alpha\Delta y_{k,\ell})\|_2\le a\,\|\nabla\varphi_{k}(y_{k,\ell})\|_2,\qquad
a:={}1-\alpha(1-\vartheta_{k,\ell})+\Theta_{k,\ell}\,\alpha^2\|\nabla\varphi_{k}(y_{k,\ell})\|_2.
\]
If $\alpha\le\hat\alpha_{k,\ell}$, then $0\le a\le1-c\,\alpha(1-\vartheta_{k,\ell})\le1$; hence
$a^2\le a$ and  the decrease condition
\begin{equation}\label{armijo}
\|\nabla\varphi_{k}(y_{k,\ell}+\alpha\Delta y_{k,\ell})\|_{2}^{2}\le(1-c\,\alpha(1-\vartheta_{k,\ell}))\|\nabla\varphi_{k}(y_{k,\ell})\|_{2}^{2} .
\end{equation}
 holds. The loop at Lines~\ref{gwhileinizio}--\ref{gwhilefine} starts at
$\alpha^0_{k,\ell}\ge\hat\alpha_{k,\ell}$ and halves the stepsize until \eqref{armijo} is satisfied.
Since $\hat\alpha_{k,\ell}>0$, it terminates after a finite number of halvings, and \eqref{alphamin} holds. Positive definiteness is preserved since the stepsize only decreases.
\end{proof}

We first show that the Newton iterates of a fixed outer iteration $k$ stay in a compact sublevel set of $f_k=\frac12\|\nabla\varphi_k\|_2^2$.

\begin{lemma}\label{lemma:compactL}
Given any $y_{k,0}\in\mathcal D$, the level set $\mathcal L_{k}=\{y\in\mathcal D : f_{k}(y)\le f_{k}(y_{k,0})\}$ is compact.
Moreover,  the iterates $y_{k,\ell}$ generated from $y_{k,0}$ by Algorithm~\ref{Newton_algo}
with the stepsize of Algorithm~\ref{backtracking_algo} belong to $\mathcal L_{k}$.
\end{lemma}

\begin{proof}
By Lemma~\ref{lemma:stepsize}, $y_{k,\ell}\in\mathcal D$ and \eqref{armijo} holds, so that
$f_{k}(y_{k,\ell+1})\le f_{k}(y_{k,\ell})$; hence $y_{k,\ell}\in\mathcal L_{k}$.

Because of the quadratic regularization term, $\varphi_{k}$ is strongly convex with modulus $\rho_{k}$ on the convex
set $\mathcal D$. Therefore, for every $y\in\mathcal D$,
\[
\rho_{k}\|y-y_{k,0}\|_{2}^2\le\big(\nabla\varphi_{k}(y)-\nabla\varphi_{k}(y_{k,0})\big)^T(y-y_{k,0})
\le\big(\|\nabla\varphi_{k}(y)\|_{2}+\|\nabla\varphi_{k}(y_{k,0})\|_2\big)\|y-y_{k,0}\|_2.
\]
Hence every $y\in\mathcal L_{k}$ satisfies $\|y-y_{k,0}\|_{2}\le2\|\nabla\varphi_{k}(y_{k,0})\|_{2}/\rho_{k}$, i.e.\ $\mathcal L_{k}$ is bounded.

To prove that $\mathcal L_{k}$ is closed, let $\{z_j\} \subseteq\mathcal L_{k}$ be a sequence converging to $z^*$.
Then $z^*\in\mathcal D\cup\partial\mathcal D$, where $\partial\mathcal D$ is the boundary of $\mathcal D$.
Assume by contradiction that $z^*$$\in\partial\mathcal D$. Because of the barrier term,
$\varphi_{k}(z_j)\to+\infty$. On the other hand, by convexity of $\varphi_{k}$,
\[
\varphi_{k}(z_j)\le\varphi_{k}(y_{k,0})+\nabla\varphi_{k}(z_j)^T(z_j-y_{k,0})\le\varphi_{k}(y_{k,0})+\|\nabla\varphi_{k}(z_j)\|_{2}\,\|z_j-y_{k,0}\|_2,
\]
and $\|z_j-y_{k,0}\|_2$ is bounded. Hence $f_{k}(z_j)\to+\infty$, which contradicts $f_{k}(z_j)\le f_{k}(y_{k,0})$.
Therefore $z^*$$\in\mathcal D$ and, by continuity of $\nabla\varphi_{k}$, $f_{k}(z^*)\le f_{k}(y_{k,0})$, that is,
$z^*\in\mathcal L_{k}$.
\end{proof}

We now show that, at a fixed outer iteration $k$, the Newton iterates and the matrices $S_{k,\ell}$ and $M_{k,\ell}$   remain bounded, with constants that may depend on $k$.

\begin{lemma}\label{lemma:bounds}
 Let $\vartheta_{k,\ell}\in(0,1)$ and let the stepsize be computed by Algorithm~\ref{backtracking_algo}. Then,
    the sequence $\{\|y_{k,\ell}\|_{2}\}$ generated by Algorithm \ref{Newton_algo} and the corresponding sequence
    $\{\|\nabla\varphi_{k}(y_{k,\ell})\|_{2}\}$ are bounded. Moreover, there exist $\widehat\lambda^{S}_{\min,k},\ \widehat\lambda^{S}_{\max,k}>0$
    such that for every $\ell$
    $$\widehat\lambda^{S}_{\min,k} I\preceq S_{k,\ell}\preceq \widehat\lambda^{S}_{\max,k} I.$$
      Finally, there exists $\lambda^M_{\max,k}>0$ such that for every $\ell$
    \begin{equation}\label{bounds_M}
    M_{k,\ell}\preceq \lambda^M_{\max,k} I.
    \end{equation}    
\end{lemma}
\begin{proof}
By Lemma~\ref{lemma:compactL}, $\{y_{k,\ell}\}\subseteq\mathcal L_{k}$ and $\mathcal L_{k}$ is compact; hence
    $\|y_{k,\ell}\|_{2}$ is bounded and $\|\nabla\varphi_{k}(y_{k,\ell})\|_{2}\le\|\nabla\varphi_{k}(y_{k,0})\|_{2}$.
    Let us now consider the second part of the thesis. We have that
    $$\lambda_{\max}(S_{k,\ell}) =\lambda_{\max}(S(y_{k,\ell}))\leq \max_{y\in\mathcal L_{k}}\lambda_{\max}(S(y)).$$
    Since the entries of the matrix $S(y) = C-\mathcal A^Ty$ are continuous functions of $y$, and for any matrix
    the eigenvalues are continuous functions of the entries of the matrix, we have that by compactness of $\mathcal L_{k}$
    the maximum exists and is finite. That is, there exists $\widehat\lambda_{\max,k}^S$ such that
    $S_{k,\ell}\preceq\widehat\lambda^S_{\max,k}I.$
    The proof for the existence of $\widehat\lambda_{\min,k}^S$ is completely analogous, since
    $\min_{y\in\mathcal L_{k}}\lambda_{\min}(S(y))>0$ because $\mathcal L_{k}$ is a compact subset of $\mathcal D$.
    Finally, by definition of $M_{k,\ell}$ in (\ref{eq:defM}), the relation (\ref{bounds_M}) follows with $\lambda^M_{\max,k} =    \frac{\sigma_{\max}^2(\bm A)}{(\widehat\lambda_{\min,k}^S)^2}.$
\end{proof}

In the following lemma we show that at any fixed outer iteration $k$ the stepsize is bounded away from zero uniformly in $\ell$, and we provide an upper bound for the criticality measure at $S_{k,\ell}$ in terms of the norm of the gradient of $\varphi_{k}$ at $y_{k,\ell}.$

\begin{lemma}\label{lemma:uniform}
Let the stepsize be computed by Algorithm~\ref{backtracking_algo},
$y_{k,0}\in\mathcal D$ with $\nabla\varphi_{k}(y_{k,0})\neq0$
 and 
\[
\underline\beta_{k}=\frac{\sqrt{\rho_{k}}}{(1+\vartheta_{\max})\|\nabla\varphi_{k}(y_{k,0})\|_2},\qquad
\overline\Theta_{k}=\frac{3\sqrt{\lambda^M_{\max,k}}\,(1+\vartheta_{\max})^2}{\rho_{k}},
\]
with $\lambda^M_{\max,k}$ given in \eqref{bounds_M}. Then, at every non-centered iteration $\ell$,
\begin{equation}\label{alphaunif}
\alpha_{k,\ell}\ge\underline\alpha_{k}:=\frac12\min\Big\{1,\ \frac{\underline\beta_{k}}{2},\
\frac{(1-c)(1-\vartheta_{\max})}{\overline\Theta_{k}\,\|\nabla\varphi_{k}(y_{k,0})\|_2}\Big\}>0 .
\end{equation}
{
Moreover
\begin{equation}\label{eq:boundd}
\delta(S_{k,\ell},\mu_{k}) \leq \frac{1+\vartheta_{\max}}{\sqrt{\rho_{k}}}\|\nabla\varphi_{k}(y_{k,\ell})\|_2.
\end{equation}
}
\end{lemma}

\begin{proof}
By Lemmas~\ref{lemma:compactL} and~\ref{lemma:bounds}, $\|M_{k,\ell}\|_2\le\lambda^M_{\max,k}$ and
$\|\nabla\varphi_{k}(y_{k,\ell})\|_2\le\|\nabla\varphi_{k}(y_{k,0})\|_2$. Therefore $\beta_{k,\ell}\ge\underline\beta_{k}$ and $\Theta_{k,\ell}\le\overline\Theta_{k}$,
see \eqref{eq:betaK}. Using these bounds and $\vartheta_{k,\ell}\le\vartheta_{\max}$ in \eqref{eq:alphahat},
the thesis follows from \eqref{alphamin}.
{
Inequality \eqref{eq:boundd} follows from \eqref{eq:deltabound} and the fact that  $\vartheta_{k,\ell}\le\vartheta_{\max}$. 
}
\end{proof}

\begin{theorem}\label{lemma:Newtoncomplexity}
Let us assume that at every iteration of Algorithm \ref{Newton_algo}, the stepsize $\alpha_{k,\ell}$ is computed by Algorithm \ref{backtracking_algo}, and that $\nabla\varphi_{k}(y_{k,0})\neq0$. Then, Algorithm \ref{Newton_algo} terminates in at most $\overline L_{k}$ iterations, with
$$\overline L_{k}=\max\Big\{0,\ \Big\lceil 2\max \left [\ln\left(\frac{1+\vartheta_{\max}}{\sqrt{{\rho_{k}}}}\frac{\|\nabla\varphi_{k}(y_{k,0})\|_2}{\tau_{k}}\right), \ln \left (\frac{\|\nabla\varphi_{k}(y_{k,0})\|_2}{\kappa_g\tau_{k}} \right) \right ]|\ln(q_{k})|^{-1} \Big\rceil\Big\},$$
where $q_{k} = 1-c\,\underline\alpha_{k}(1-\vartheta_{\max})$ and $\underline\alpha_{k}$ is given in
Lemma~\ref{lemma:uniform}.
\end{theorem}

\begin{proof}
At every non-centered iteration $\ell$, the condition \eqref{armijo}, Lemma~\ref{lemma:uniform}
and $\vartheta_{k,\ell}\le\vartheta_{\max}$ give
\begin{equation}\label{eq:linear}
\|\nabla\varphi_{k}(y_{k,\ell+1})\|_2^{2}\leq (1-c\alpha_{k,\ell}(1-\vartheta_{k,\ell}))\|\nabla\varphi_{k}(y_{k,\ell})\|_2^{2}
\leq q_{k}\,\|\nabla\varphi_{k}(y_{k,\ell})\|_2^{2},
\end{equation}
which implies $\|\nabla\varphi_{k}(y_{k,\ell})\|_2\leq q_{k}^{\ell/2}\|\nabla\varphi_{k}(y_{k,0})\|_2$. Therefore, from (\ref{eq:boundd}) we have
\begin{equation*}
\delta(S_{k,\ell},\mu_{k})\leq \frac{1+\vartheta_{\max}}{\sqrt{{\rho_{k}}}}\|\nabla\varphi_{k}(y_{k,\ell})\|_2
\leq \frac{1+\vartheta_{\max}}{\sqrt{{\rho_{k}}}}\, q_{k}^{\ell/2}\|\nabla\varphi_{k}(y_{k,0})\|_2,
\end{equation*}
and therefore we have that $\delta(S_{k,\ell},\mu_{k})\leq\tau_{k}$ and $\|\nabla\varphi_{k}(y_{k,\ell})\|_2\leq \kappa_g \tau_{k}$ if
iteration $\ell=\overline L_{k}$ is reached ($q_{k}<1$). Since $\|\xi_{k,\ell}\|=\|\nabla\varphi_{k}(y_{k,\ell})\|_2$, the stopping criterion on
Line~\ref{stopcenter} is  satisfied and the algorithm terminates after at most $\overline L_{k}$ iterations, followed by the last full step.
\end{proof}

Note that, for a fixed outer iteration $k$, the number of iterations needed in the worst case is of the
order of $\ln(\frac{1}{\tau_{k}})$. It also depends on the value of the constant $\rho_{k}$, both explicitly and through
$q_{k}$, since $\underline\alpha_{k}$ gets small as $\rho_{k}$ gets small, and suggests to use sequences $\{\rho_k\}$ uniformly
bounded away from zero, that implies that $\delta_k$ has to go to zero as $\mu_k$ or slower.
Note also that $\lambda^M_{\max,k}$ and $\|\nabla\varphi_{k}(y_{k,0})\|_2$ depend on $k$.

\paragraph{Remark.}
Since $\delta(S_{k,\ell},\mu_{k})$ is computed at line~\ref{comp_delta} of Algorithm~\ref{Newton_algo}, in
Algorithm~\ref{backtracking_algo} the initialization $\alpha_{k,\ell}=1$ and the first loop (Line~\ref{spdwhileinizio2})
can be replaced by the single initialization
\[
\alpha_{k,\ell}\gets\min\Big\{1,\ \frac{1}{2\,\delta(S_{k,\ell},\mu_{k})}\Big\}
\]
(with $\alpha_{k,\ell}\gets1$ if $\delta(S_{k,\ell},\mu_{k})=0$), while the second loop is unchanged.
This choice guarantees $\alpha_{k,\ell}\,\delta(S_{k,\ell},\mu_{k})\le\frac12$ and hence
$S_{k,\ell}+\alpha_{k,\ell}\Delta S_{k,\ell}\succ0$, without testing positive definiteness in a loop.
All the results above still hold, since by \eqref{eq:deltabound} this initial value is not smaller than
$\min\{1,\beta_{k,\ell}/2\}$.
On the other hand, it can be smaller than the stepsize returned by the original first loop and 
the unit step is tried only if $\delta(S_{k,\ell},\mu_{k})\le\frac12$.

\subsubsection{Convergence analysis of Algorithm \name{}}\label{eq:convRIDLB}
Let $\bar\ell_{k}$ be the iteration at which the stopping criterion at Line~\ref{stopcenter} of
Algorithm~\ref{Newton_algo} is satisfied in the $k$th call, and let
$\bar y_{k}=y_{k,\bar\ell_{k}}$, $\bar S_{k}=S_{k,\bar\ell_{k}}$, $\overline{\Delta y}_{k}=\Delta y_{k,\bar\ell_{k}}$, $\overline{\Delta S}_{k}=\Delta S_{k,\bar\ell_{k}}$ and
$\bar r_{k}=r_{k,\bar\ell_{k}}$. Before returning, Algorithm~\ref{Newton_algo} takes a last full Newton step, that is,
\begin{equation}\label{eq:outer_update}
y_{k+1}=\bar y_{k}+\overline{\Delta y}_{k},\qquad S_{k+1}=\bar S_{k}+\overline{\Delta S}_{k} ,
\end{equation}
and the corresponding primal approximation is
\[
X_{k+1}:=X(\bar S_{k},\mu_k)=\mu_k\big(\bar S_{k}^{-1}-\bar S_{k}^{-1}\overline{\Delta S}_{k}\,\bar S_{k}^{-1}\big).
\]
Note that $X_{k+1}$ is introduced only for the analysis and is never
formed in practice; it is computed explicitly only at the end of the
algorithm, when $\mu_k<\epsilon$ and the final primal approximation
is needed.
The stopping criterion gives
\begin{equation}\label{eq:outer_stop}
\delta(\bar S_{k},\mu_k)\le\tau_k<1,\qquad\|\nabla\varphi_k(\bar y_{k})\|_2\le\kappa_g\tau_k ,
\end{equation}
and, by \eqref{res_bound} and $\vartheta_{k,\bar\ell_{k}}\le\vartheta_{\max}$,
\begin{equation}\label{eq:outer_r}
\|\bar r_{k}\|_2\le\vartheta_{\max}\kappa_g\tau_k .
\end{equation}
Letting $N_{k}:=\bar S_{k}^{-1/2}\overline{\Delta S}_{k}\,\bar S_{k}^{-1/2}$, so that $\|N_{k}\|_F=\delta(\bar S_{k},\mu_k)$, we have
\begin{equation}\label{eq:outer_fact}
S_{k+1}=\bar S_{k}^{1/2}(I+N_{k})\bar S_{k}^{1/2},\qquad X_{k+1}=\mu_k\,\bar S_{k}^{-1/2}(I-N_{k})\bar S_{k}^{-1/2}.
\end{equation}
Since $\|N_{k}\|_2\le\|N_{k}\|_F<1$, both $S_{k+1}$ and $X_{k+1}$ are positive definite. Moreover, by \eqref{normeq2},
the pair $(y_{k+1},S_{k+1})$ is dual feasible.

The following result shows that eventually the primal feasibility is recovered.

\begin{theorem}\label{teo:primal_feasibility}
Let us assume that at every iteration of Algorithm \ref{Newton_algo}, the stepsize $\alpha_{k,\ell}$ is computed by
Algorithm \ref{backtracking_algo}, and that there exists $\vartheta_{\max}<1$ such that
$\vartheta_{k,\ell}\leq\vartheta_{\max}$ for every $k$ and $\ell$. Then, we have
\begin{equation}\label{eq:primal}
\|\mathcal{A}(X_{k+1})-b\|_2\le \vartheta_{\max}\kappa_g\,\mu_k\tau_k+\delta_k\|y_{k+1}-y_k\|_2.
\end{equation}
\end{theorem}

\begin{proof}
By Proposition~\ref{prop:cent}, applied at $\bar S_{k}$ with $\yy_{k}=y_k$, and by \eqref{eq:outer_update},
\begin{equation}\label{eq:outer_res}
\mathcal A(X_{k+1})-b=\mu_k \bar r_{k}-\delta_k(\bar y_{k}-y_k+\overline{\Delta y}_{k})=\mu_k \bar r_{k}-\delta_k(y_{k+1}-y_k) .
\end{equation}
The thesis follows from \eqref{eq:outer_r}.
\end{proof}

The following result provides bounds on the duality gap that yield the convergence of the \name{} method.

\begin{lemma}\label{bound1} 
Let us assume that at every iteration of Algorithm \ref{Newton_algo}, the stepsize $\alpha_{k,\ell}$ is computed by Algorithm \ref{backtracking_algo}. Then, we have
\begin{equation}\label{duality_gap}
{\cal Z}_{k,-}\le \frac{C \bullet X_{k+1} - b^T y_{k+1}}{n} \le {\cal Z}_{k,+},
\end{equation}
where
\begin{eqnarray*}
{\cal Z}_{k,-}&=&\mu_k\Big(1-\frac{\tau_k}{\sqrt n}-\vartheta_{\max}\kappa_g\,\tau_k\frac{\|y_{k+1}\|_2}{n}\Big)
-\frac{\delta_k}{n}\|y_{k+1}\|_2\,\|y_{k+1}-y_k\|_2,\\
{\cal Z}_{k,+}&=&\mu_k\Big(1+\frac{\tau_k}{\sqrt n}+\vartheta_{\max}\kappa_g\,\tau_k\frac{\|y_{k+1}\|_2}{n}\Big)
+\frac{\delta_k}{n}\|y_{k+1}\|_2\,\|y_{k+1}-y_k\|_2.
\end{eqnarray*}
\end{lemma}

\begin{proof}
Note that $b = {\mathcal{A}}(X_{k+1}) - \mu_k \bar r_{k}+\delta_k (y_{k+1} - y_k)$,
where $\bar r_{k}$ is the residual vector of the last computed Newton step.
Hence, following the proof of Lemma 5.8 in \cite{deKlerk} we get
\begin{eqnarray*}
C \bullet X_{k+1} - b^T y_{k+1}
& = & C \bullet X_{k+1} - \big({\mathcal{A}}(X_{k+1}) - \mu_k \bar r_{k}+\delta_k (y_{k+1} - y_k)\big)^T y_{k+1} \\
& = & (C - {\mathcal{A}}^T y_{k+1}) \bullet X_{k+1} + \mu_k \bar r_{k}^T y_{k+1}
{}-{}\delta_k (y_{k+1} - y_k)^T y_{k+1}.
\end{eqnarray*}
Using the dual feasibility of $(y_{k+1},S_{k+1})$ we get
\begin{equation}\label{dgap}
C \bullet X_{k+1} - b^T y_{k+1} = S_{k+1} \bullet X_{k+1} + \mu_k \bar r_{k}^T y_{k+1}
{}-{}\delta_k (y_{k+1} - y_k)^T y_{k+1}.
\end{equation}
Moreover, by \eqref{eq:outer_fact},
\[
S_{k+1}\bullet X_{k+1}=\mu_k\,\mathrm{tr}\big((I+N_{k})(I-N_{k})\big)=\mu_k\big(n-\|N_{k}\|_F^2\big),
\]
so that, by \eqref{eq:outer_stop} and since $\tau_k^2\le\tau_k\sqrt n$,
\begin{equation}\label{trace}
n - \tau_k \sqrt{n} {}\le n-\tau_k^2 \le \frac{S_{k+1} \bullet X_{k+1}}{\mu_k} \le n\le{} n + \tau_k \sqrt{n}.
\end{equation}
We get the thesis by combining the above equation with (\ref{dgap}), \eqref{eq:outer_r} and the
Cauchy-Schwarz inequality.
\end{proof}

We conclude that primal feasibility and the duality gap are recovered in the limit.
\begin{corollary}\label{cor:primal}
Under the assumptions of Theorem~\ref{teo:primal_feasibility}, if the sequence $\{y_k\}$ is bounded and
$\lim_{k\to +\infty}\mu_k = \lim_{k\to +\infty} \delta_k = 0$, then 
$$\lim_{k\to +\infty} \mathcal A(X_{k+1})=  b \quad 
\mbox{ and } \quad 
\lim_{k\to +\infty} C \bullet X_{k+1} - b^T y_{k+1} = 0.$$
\end{corollary}
\begin{proof}
The claim follows from \eqref{eq:primal} and  \eqref{duality_gap} since $\tau_k<1$.
\end{proof}

\section{Randomized Nystr{\"o}m Preconditioned Regularized Dual Logarithmic Barrier Method}\label{sec:RNys-\name{}}
In this section, we combine Algorithm \name{} with a preconditioning strategy based on
\RNys preconditioners. We will refer to the arising procedure as the \name{}--RNys, and describe its main computational components.
We first describe the \RNys preconditioners and then we will focus on
 the inner procedure \textsc{Inexact\_Newton} (Algorithm \ref{Newton_algo}) employing such preconditioners and on the properties of the Algorithm \name{}--RNys.

\subsection{Randomized Nystr{\"o}m Preconditioner}\label{subsec:RNys-\name{}}

In this section the matrix to be approximated is $M_{k,\ell}$, at Newton iteration $\ell$ of outer iteration $k$, and all the related
quantities carry the indices $(k,\ell)$ (the target rank $s$ and the oversampling parameter $p$, which may also be chosen at each iteration, are left without indices). The \RNys preconditioner is based on a low-rank approximation constructed from randomized sampling.
Let \(
M_{\rho,k,\ell} = M_{k,\ell}+ \rho_{k} I \) where \(M_{k,\ell} \in \mathbb{SR}^{m\times m}
\)
 is a symmetric positive semidefinite matrix and $\rho_{k}>0$. In addition,  let $s$ be the target rank and
\(
\Omega_{k,\ell} \in \mathbb{R}^{m \times (s+p)}
\)
be a random Gaussian matrix whose entries are independently sampled from a standard normal distribution.
The parameter $p$ is the so called oversampling parameter and
\(
s+p \ll m
\)
denotes the sketch dimension. Defining
\[
Y_{k,\ell} = M_{k,\ell}\Omega_{k,\ell} \in \mathbb{R}^{m \times (s+p)},
\]
the matrix $Y_{k,\ell}$ is referred to as a \emph{sketch} of $M_{k,\ell}$. Computing $Y_{k,\ell}$ requires only $s+p$ matrix--vector products with $M_{k,\ell}$. A \RNys approximation of $M_{k,\ell}$ associated with the subspace spanned by the columns of $\Omega_{k,\ell}$ is given by \cite{frangella2023randomized}
\begin{equation}
\widetilde M_{k,\ell}
=
(M_{k,\ell}\Omega_{k,\ell})
(\Omega_{k,\ell}^{T}M_{k,\ell}\Omega_{k,\ell})^{\dagger}
(M_{k,\ell}\Omega_{k,\ell})^{T}
=
Y_{k,\ell}(\Omega_{k,\ell}^{T}Y_{k,\ell})^{\dagger}Y_{k,\ell}^{T},
\label{eq:nystrom}
\end{equation}
where $(\cdot)^{\dagger}$ denotes the Moore--Penrose pseudoinverse.
The  approximation $\widetilde M_{k,\ell}$ of $M_{k,\ell}$ has rank at most $s+p$. To truncate the rank to $s$, the best   rank-$s$ approximation $\widehat M_{k,\ell}$ of
$\widetilde M_{k,\ell}$ is computed.
An important feature of \eqref{eq:nystrom} is that, once the sketch matrix $Y_{k,\ell}$ has been formed, the approximation can be assembled without any additional access to the original matrix $M_{k,\ell}$. Furthermore, the rank of $\widehat M_{k,\ell}$ is at most $s$, making it an efficient low-rank surrogate for large-scale positive semidefinite matrices. We stress that computing the approximation directly as in \eqref{eq:nystrom} may cause numerical instabilities \cite{Tropp2020randomized, tropp2017fixed}. 
We therefore compute the randomized Nystr\"om approximation $\widehat M_{k,\ell}=\widehat U_{k,\ell,s}\widehat\Lambda_{k,\ell,s}\widehat U_{k,\ell,s}^T$
of $M_{k,\ell}\in\mathbb{S}\mathbb{R}^{m\times m}$, with target rank $s$ and oversampling parameter $p$,
by the stabilized procedure of \cite[Algorithm~16]{Tropp2020randomized} and \cite{tropp2017fixed}, which uses a small numerical
shift of the sketch $M_{k,\ell}\Omega_{k,\ell}$ and removes it from the computed eigenvalues
\cite{tropp2017fixed}.

Given the eigenvalue decomposition \(
\widehat M_{k,\ell}=\widehat{U}_{k,\ell,s}\widehat{\Lambda}_{k,\ell,s}\widehat{U}_{k,\ell,s}^{T}
\)  of the \RNys  approximation, letting $\widehat\lambda_{k,\ell, i}=\widehat \Lambda_{k,\ell,s}(i, i)$, $i=1,\ldots,s$ and assuming $\widehat\lambda_{k,\ell,1}\ge \ldots\ge \widehat\lambda_{k,\ell,s}$, the randomized Nystr{\"o}m preconditioner of $M_{\rho,k,\ell}$ and its inverse have the following forms \cite{frangella2023randomized}:
\begin{align}\label{RNys}
\mathcal{P}_{k,\ell}
=\frac{1}{\widehat\lambda_{k,\ell,s} + \rho_{k}}\,
\widehat{U}_{k,\ell,s}(\widehat{\Lambda}_{k,\ell,s} + \rho_{k} I)\widehat{U}_{k,\ell,s}^{T}
+
(I -  \widehat U_{k,\ell,s}\widehat U_{k,\ell,s}^{T}),
\end{align}
\begin{align}\label{inv_RNys}
    \mathcal{P}_{k,\ell}^{-1}
=
(\widehat\lambda_{k,\ell,s} + \rho_{k})\,
\widehat{U}_{k,\ell,s}(\widehat{\Lambda}_{k,\ell,s} + \rho_{k} I)^{-1}\widehat{U}_{k,\ell,s}^{T}
+
(I - \widehat{U}_{k,\ell,s}\widehat{U}_{k,\ell,s}^{T}),
\end{align}

A key advantage of the \RNys preconditioner is that its
$m \times m$ matrix representation is never formed explicitly. Instead,
the preconditioner is stored and applied implicitly through the factors
$\widehat{U}_{k,\ell,s}$, $\widehat{\Lambda}_{k,\ell,s}$, and the regularization parameter
 $\rho_{k}$ as a linear operator.

Once the rank-${s}$ \RNys approximation has been
computed, the associated preconditioner can be constructed without any
additional setup cost. Consequently, the total construction cost of the
preconditioner coincides with that of the Nystr\"om approximation,
namely $O(T_M ({s}+p) + m ({s}+p)^2)$, where $T_M$ is the cost of a matvec with $M_{k,\ell}$.

Furthermore, both the preconditioner and its inverse can be applied
efficiently. Each application requires only $O(m{s})$
arithmetic operations, with the dominant cost arising from
multiplications involving $\widehat{U}_{k,\ell,s}$ and $\widehat{U}^{T}_{k,\ell,s}$. The
storage requirement is likewise modest, amounting to $O(m{s})$. These
computational and memory advantages make the \RNys
preconditioner particularly attractive for large-scale optimization
problems.

An important  quantity in the  analysis of  the
preconditioner given in \cite{frangella2023randomized} is the
 \textit{effective dimension} of the regularized matrix $M_{\rho,k,\ell}$  defined as 
\begin{equation}\label{eq:deff}
d_{\mathrm{eff}}(M_{\rho,k,\ell}) =\mathrm{tr}(M_{k,\ell} (M_{k,\ell}+\rho_{k} I)^{-1})=\sum_{i=1}^m \frac{\lambda_i}{\lambda_i +\rho_{k}},
\end{equation}
where $\lambda_i$, $i=1,\ldots,m$, are the eigenvalues of $M_{k,\ell}$.
The ratio $\frac{\lambda_i}{\lambda_i +\rho_{k}}$ is close to $1$ if $\lambda_i\gg \rho_{k}$ and close to  $\frac{\lambda_i}{\rho_{k}}$ if $\lambda_i\ll \rho_{k}.$ Thus $d_{\mathrm{eff}}(M_{\rho,k,\ell})$ is a smoothed count of the eigenvalues of $M_{k,\ell}$ that are greater than or equal to $\rho_{k}.$
\citet{nysadmm} show that, given $\zeta \in (0,1)$, if the sketch size is ${s}= \mathcal{O}\left(d_{\mathrm{eff}}(M_{\rho,k,\ell}) +\ln(\frac{1}{\zeta})\right),$ then with probability at least $1-\zeta,$ the condition number of the preconditioned matrix is bounded by a constant. Consequently, the Nystr\"om PCG can achieve a relative error in the computation of the solution of the order of a prescribed tolerance $\Gamma\in(0,1)$ in  $\mathcal{O}(\ln(\frac{1}{\Gamma}))$ iterations, independent of the condition number of $M_{k,\ell}$, as stated in
the following result that  plays a key role in our subsequent analysis.
\begin{lemma}\cite[Theorem 4.1 and Corollary 4.2]{nysadmm}\label{nys_lemma1}
    Let $\rho_{k}> 0$ and $\zeta \in (0,1)$, consider the regularized system
    \begin{equation}\label{reg_system}
        (M_{k,\ell} +\rho_{k} I )\Delta y = \xi_{k,\ell}.
    \end{equation}
    Consider the Nystr{\"o}m preconditioner $\mathcal{P}_{k,\ell}$ built with $p=0$ (no oversampling and truncation) and  the sketch size \[s\geq 8\Big(\sqrt{d_{\mathrm{eff}}(M_{\rho,k,\ell})} + \sqrt{8\ln(16/\zeta)}\Big)^2,\]
    with $s=m$ whenever the right-hand side exceeds $m$. Let $\Delta y^{\star}_{k,\ell}$ denote the solution of \eqref{reg_system}, $\{ \Delta y^{(j)}_{k,\ell}\}_{j\geq 0}$ denote the iterates generated by the Nystr{\"o}m PCG for \eqref{reg_system} with $\Delta y^{(0)}_{k,\ell}=0$, $M_{\rho,k,\ell}=M_{k,\ell}+\rho_{k} I$ and $M^p_{\rho,k,\ell}={\cal P}_{k,\ell}^{-1/2} M_{\rho,k,\ell} {\cal P}_{k,\ell}^{-1/2}$. Then with probability at least $1-\zeta,$ it holds true that  $K_2( M^p_{\rho,k,\ell})\le 8$ and, for $j\ge1$,
    \begin{equation}\label{eq:pcg_error}
    \frac{\|\Delta y^{(j)}_{k,\ell} -\Delta y^{\star}_{k,\ell} \|_{M_{\rho,k,\ell}}}{\|\Delta y^{\star}_{k,\ell}\|_{M_{\rho,k,\ell}}} \leq \left (\frac{1}{2}\right )^{j-1}.
    \end{equation}
\end{lemma}
\begin{proof} See the proofs of \cite[Theorem 4.1 and Corollary 4.2]{nysadmm}.
\end{proof}
\subsection{The \name{}--RNys Algorithm}
In this subsection, we introduce the \RNys preconditioned regularized inexact dual logarithmic barrier (\name{}--RNys) method.  At each iteration of the inexact Newton method of the \name{} Algorithm \ref{dual_algo}, the normal equation in Step \ref{startdeltay} of Algorithm \ref{Newton_algo}, given in \eqref{Newton-system}, is solved approximately using the PCG method with the \RNys preconditioner $\mathcal{P}_{k,\ell}$ constructed using the randomized Nystr{\"o}m approximation of $M_{k,\ell}$ as described in \cite[Algorithm~16]{Tropp2020randomized}. We will refer to such a procedure as the \RNys preconditioned conjugate gradient (RNys-PCG) method, and  we present several convergence results for the RNys-PCG method applied to the linear system \eqref{Newton-system}.

Since $M_{k,\ell}$ changes with $\ell$, a new preconditioner $\mathcal P_{k,\ell}$ is built at every Newton iteration, using a test matrix 
$\Omega_{k,\ell}$ drawn independently of the previous ones. RNys-PCG starts from the null vector and is stopped as soon as the residual
condition \eqref{res_bound} is satisfied. 
Hence the inexact step of Algorithm~\ref{Newton_algo} is $\Delta y_{k,\ell}=\Delta y^{(j)}_{k,\ell}$, where $j$ is the first RNys-PCG iteration at which \eqref{res_bound} holds.

Since the test matrices $\Omega_{k,\ell}$ are random, the sequence of iterates generated by
\name{}--RNys is a stochastic process. However, the inexactness condition \eqref{res_bound} is not
probabilistic: RNys-PCG is stopped as soon as the computed residual satisfies
$\|r_{k,\ell}\|_2\le\vartheta_{k,\ell}\|\xi_{k,\ell}\|_2$, a quantity that is available at each PCG
iteration, and PCG in exact arithmetic reaches this condition in at most $m$ iterations. Hence
\eqref{res_bound} holds for every realization of $\Omega_{k,\ell}$. Since all the results of Section~\ref{sec:conv} are derived using only \eqref{res_bound} and
$\vartheta_{k,\ell}\le\vartheta_{\max}$, they hold surely, whatever the realization of the
preconditioners. Randomness affects only the number of RNys-PCG iterations, that is, the
computational cost, and this is what Lemmas~\ref{nys_lemma2} and~\ref{lemma:totalCG} and
Theorem~\ref{teo:highprob} bound, in probability and in expectation.

In what follows the expectation   will be denoted by the symbol $ \mathbb{E}[\cdot]$. 

\begin{lemma}\label{nys_lemma2}
Let the assumptions of Lemma~\ref{lemma:bounds} and Lemma \ref{nys_lemma1} hold at a fixed outer iteration $k$. 
    Assume that $\{\Delta y^{(j)}_{k,\ell}\}_{j\geq 0}$ denotes the generated iterates using the PCG, starting with the null initial guess. Then,
    letting
    \begin{equation}\label{eq:Crho}
    C_{\rho,k}=4\sqrt 2 \sqrt{\frac{\lambda^M_{\max,k}+\rho_{k}}{{\rho_{k}}}},
    \end{equation}
    with probability at least $1-\zeta,$ after
    \begin{equation}\label{pcg-iter}
    j_{k,\ell} =\left \lceil\frac{\log\left(\frac{ C_{\rho,k}}{\vartheta_{k,\ell}}\right)}{\ln(2)}\right \rceil
    \end{equation}
    iterations, the residual satisfies
    \begin{equation}\label{ineq-res}
        \|(M_{k,\ell} +\rho_{k} I)\Delta y^{(j_{k,\ell})}_{k,\ell}-\xi_{k,\ell}\|_2\leq \vartheta_{k,\ell} \|\xi_{k,\ell}\|_2.
    \end{equation}
\end{lemma}
\begin{proof}
    Denote the regularized matrix as  $M_{\rho,k,\ell}= M_{k,\ell} +\rho_{k} I$, the preconditioned matrix as
   $ M^p_{\rho,k,\ell}= {\cal P}_{k,\ell}^{-1/2} M_{\rho,k,\ell} {\cal P}_{k,\ell}^{-1/2}$
    and let $\Delta y^{\star}_{k,\ell}$ be the solution of the regularized system \eqref{reg_system}.

    Consider the residual at the $j$-th iteration of the preconditioned PCG, and let $\Delta w^{(j)}_{k,\ell}={\cal P}_{k,\ell}^{1/2}\Delta y^{(j)}_{k,\ell}$: \[\begin{aligned}r^{p,(j)}_{k,\ell} &= {\cal P}_{k,\ell}^{-1/2} M_{\rho,k,\ell} {\cal P}_{k,\ell}^{-1/2} \Delta w^{(j)}_{k,\ell} - {\cal P}_{k,\ell}^{-1/2}\xi_{k,\ell}\\ &= {\cal P}_{k,\ell}^{-1/2} M_{\rho,k,\ell}  \Delta y^{(j)}_{k,\ell} - {\cal P}_{k,\ell}^{-1/2}\xi_{k,\ell}{}={\cal P}_{k,\ell}^{-1/2}r^{(j)}_{k,\ell},\qquad r^{(j)}_{k,\ell}=M_{\rho,k,\ell}\Delta y^{(j)}_{k,\ell}-\xi_{k,\ell}.\end{aligned}\]
    Then, using  \cite[Lemma 2.3.2]{kelley}
 and   Lemma \ref{nys_lemma1}, with probability at least $1-\zeta,$
 we get
    \begin{equation}\label{res_prec}
    \frac{\|r^{p,(j)}_{k,\ell}\|_2}{\| {\cal P}_{k,\ell}^{-1/2}\xi_{k,\ell}\|_2} \le  \sqrt{K_2(M^p_{\rho,k,\ell} )} \frac{ \|\Delta y^{(j)}_{k,\ell} - \Delta y^{\star}_{k,\ell}\|_{M_{\rho,k,\ell}}}{\|\Delta y^{\star}_{k,\ell}\|_{M_{\rho,k,\ell}}}\le 2\sqrt{2} \left (\frac{1}{2}\right)^{j-1}.
 \end{equation}
 In addition, observe that $r^{(j)}_{k,\ell}={\cal P}_{k,\ell}^{1/2}r^{p,(j)}_{k,\ell}$ implies
 \begin{equation}\label{res_unprec}
 \frac{\|r^{(j)}_{k,\ell}\|_2}{\| \xi_{k,\ell}\|_2}\le K_2({\cal P}_{k,\ell}^{-1/2})
 \frac{\|r^{p,(j)}_{k,\ell}\|_2}{\| {\cal P}_{k,\ell}^{-1/2}\xi_{k,\ell}\|_2}.
 \end{equation}
 By \eqref{RNys}, the eigenvalues of ${\cal P}_{k,\ell}$ are $(\widehat\lambda_{k,\ell, i}+\rho_{k})/(\widehat\lambda_{k,\ell,s}+\rho_{k})\ge1$,
 $ i=1,\ldots,s$, and $1$ with multiplicity $m-s$. Hence, $\|{\cal P}_{k,\ell}\|_2=\frac{\widehat \lambda_{k,\ell,\PK{1}}+\rho_{k}}{\widehat \lambda_{k,\ell,s}+\rho_{k}}$ and $\|{\cal P}_{k,\ell}^{-1}\|_2\le1$.
Then,
$K_2({\cal P}_{k,\ell}^{-1/2})\le \sqrt{\frac{\widehat\lambda_{k,\ell,1}+\rho_{k}}{\widehat\lambda_{k,\ell,s}+\rho_{k}}}\le\sqrt{\frac{\lambda^M_{\max,k}+\rho_{k}}{\rho_{k}}}$, since \cite[Lemma 2.1]{frangella2023randomized} ensures that
$\widehat M_{k,\ell}\preceq M_{k,\ell}$, and therefore $\widehat \lambda_{k,\ell,1}\le\|M_{k,\ell}\|\le\lambda^M_{\max,k}$. Finally,
by \eqref{res_prec} and \eqref{res_unprec} it follows
$$
\frac{\|r^{(j)}_{k,\ell}\|_2}{\|\xi_{k,\ell}\|_2}\le \sqrt{\frac{\lambda^M_{\max,k}+\rho_{k}}{\rho_{k}}}\; 2\sqrt{2} \left (\frac{1}{2}\right)^{j-1}
{}=C_{\rho,k}\left(\frac12\right)^{j},
$$
and this yields the thesis.
\end{proof}

\vspace{2mm}
We now give the expected complexity, in terms of inner Newton  and  RNys-PCG iterations, of
Algorithm \name{}--RNys.

Let us introduce the following quantities:
\begin{itemize}
    \item $K_\epsilon$: index of the last outer iteration of Algorithm \ref{dual_algo}, that is, the first $k$ such that $\mu_k\leq \epsilon$,
    \item $\bar\ell_k$: index of the last iteration of Algorithm \ref{Newton_algo} (inexact Newton iterations) at outer iteration $k\in\{0,\dots,K_\epsilon\}$, already introduced in Section~\ref{sec:conv_dual}, that is, the iteration at which $\delta(S_{k,\ell}, \mu_k){}\le{}\tau_k$ and $\| \xi_{k,\ell}\|_2\le \kappa_g\tau_k$, 
    \item $I_{k,\ell}$: number of iterations of RNys-PCG at Newton iteration $\ell\in\{0,\dots,\bar\ell_k\}$ of outer iteration $k\in\{0,\dots,K_\epsilon\}$, to achieve $\|r_{k,\ell}\|_2\leq\vartheta_{k,\ell}\|\xi_{k,\ell}\|_2$.
\end{itemize}

To derive a worst-case upper bound on the number of inner Newton iterations, we assume that the norm of the primal iterates is uniformly bounded for every realization of the process. In this regard, we emphasize that since \eqref{res_bound} holds for every realization of the test matrices, the qualitative behavior of our stochastic method mirrors that of its deterministic counterpart, where this assumption is likewise needed.

\begin{ass}\label{ass:main}
Assume that there exists a constant $\Psi>0$ such that for any realization $\|X_{k+1}\|_2\le \Psi$, for any $k=0,\ldots,K_\epsilon$. 

Moreover, assume $\rho_k=\rho$ for any $k$ (that is, $\delta_0=\rho\mu_0$ and $\nu=\sigma$), and that there exist constants
$0<\tau_{\min}\le\bar\tau<1$ and $0<\vartheta_{\min}\le\vartheta_{\max}<1$ such that $\tau_k\in[\tau_{\min},\bar\tau]$ and
$\vartheta_{k,\ell}\in[\vartheta_{\min},\vartheta_{\max}]$ for every $k$ and $\ell$. Finally, the stepsize is computed by
Algorithm~\ref{backtracking_algo}. The constants $\Psi$, $\rho$, $\tau_{\min}$, $\bar\tau$, $\vartheta_{\min}$ and
$\vartheta_{\max}$ are deterministic, and the above conditions hold for every realization of the test matrices. 
\end{ass}

Under Assumption \ref{ass:main}  we can prove the following lower bound, independently of $k$,  for the eigenvalues of $S_k$.

\begin{lemma} \label{lem:bound}
  Assume that Assumption \ref{ass:main} holds, and let $\mu_{\min}=\min\{\mu_0,\sigma\epsilon\}$.
  Then, for any $k\le K_\epsilon$,
\begin{equation}\label{Snext}
S_{k+1}\succeq\frac{\mu_k(1-\tau_k^2)}{\Psi}\,I,
\end{equation}
and consequently, for every $k=0,\ldots,K_\epsilon$,
\begin{equation}\label{Smin}
\lambda_{\min}(S_k)\ge s_{\min}:=\min\Big\{\lambda_{\min}(S_0),\ \frac{\mu_{\min}(1-\bar\tau^2)}{\Psi}\Big\}>0 .
\end{equation}
\end{lemma}
\begin{proof}
By \eqref{eq:outer_fact}, the matrix $S_{k+1}X_{k+1}$ is similar to $\mu_k(I+N_{k})(I-N_{k})=\mu_k(I-N_{k}^2)$, where $N_{k}$ is symmetric and,
by \eqref{eq:outer_stop}, $\|N_{k}\|_2\le\|N_{k}\|_F\le\tau_k<1$. Since $X_{k+1}^{1/2}S_{k+1}X_{k+1}^{1/2}$ has the same eigenvalues, we get
\[
X_{k+1}^{1/2}S_{k+1}X_{k+1}^{1/2}\succeq\mu_k(1-\tau_k^2)I,
\qquad\mbox{that is,}\qquad
S_{k+1}\succeq\mu_k(1-\tau_k^2)X_{k+1}^{-1},
\]
and \eqref{Snext} follows from $X_{k+1}^{-1}\succeq\Psi^{-1}I$. As to \eqref{Smin}, by the updating rule of $\mu_k$ and the
definition of $K_\epsilon$, we have $\mu_k\ge\mu_{K_\epsilon}\ge\mu_{\min}$ for every $k\le K_\epsilon$.
\end{proof}

The bound \eqref{Smin} concerns the starting point of each call of Algorithm~\ref{Newton_algo}. The next lemma extends it to all the inner iterates.

\begin{lemma}\label{lem:inner}
Let $k$ be fixed, $\yy_{k}=y_k$ (so that $y_{k,0}=y_k$), and let $\mathcal L_k=\{y\in\mathcal D:\ f_k(y)\le f_k(y_{k,0})\}$ be the level set of Lemma~\ref{lemma:compactL}. 
Then, for every $y\in\mathcal L_k$, and for any realization
\begin{equation}\label{eq:inner}
S(y)\succeq\frac{1}{2+\|\nabla\varphi_k(y_k)\|_{2}^2/\rho_k}\,S_k .
\end{equation}
\end{lemma}

\begin{proof}
Since $f_k=\frac12\|\nabla\varphi_k\|_{2}^2$ and $y_{k,0}=y_k$, a point $y$ belongs to $\mathcal L_k$ if and only if $S(y)\succ0$ and $\|\nabla\varphi_k(y)\|\le\|\nabla\varphi_k(y_k)\|_2$. 
Let $y\in\mathcal L_k$, $d=y-y_k$ and $E=S_k^{-1/2}\big(S(y)-S_k\big)S_k^{-1/2}$, with eigenvalues $e_i>-1$. As
 $\nabla\varphi_k(y)=-\frac{1}{\mu_k}b+\mathcal A(S^{-1}(y))+\rho_k(y-y_k)$ and $S(y)-S_k=-\mathcal A^Td$, then 
\[
\big(\nabla\varphi_k(y)-\nabla\varphi_k(y_k)\big)^Td
=\big(S(y)^{-1}-S_k^{-1}\big)\bullet\big(S_k-S(y)\big)+\rho_k\|d\|_{2}^2
=\sum_{i=1}^n\frac{e_i^2}{1+e_i}+\rho_k\|d\|_{2}^2 .
\]
The left-hand side is not larger than $2\|\nabla\varphi_k(y_k)\|_2\|d\|_2$. Therefore,
\[
\sum_{i=1}^n\frac{e_i^2}{1+e_i}\le2\|\nabla\varphi_k(y_k)\|_2\|d\|-\rho_k\|d\|_{2}^2\le\frac{\|\nabla\varphi_k(y_k)\|_{2}^2}{\rho_k}=:\Gamma_k .
\]
Let $t=1+\min_ie_i$. If $t<1$, then $(1-t)^2/t\le\Gamma_k$, which implies $t\ge1/(\Gamma_k+2)$; the same bound is obvious if
$t\ge1$. Hence $I+E\succeq(\Gamma_k+2)^{-1}I$, that is \eqref{eq:inner}.
\end{proof}

\begin{lemma}\label{lem:uniformk}
Assume that Assumption~\ref{ass:main} holds, and let
\[
\bar g=\frac{\sigma_{\max}(\bm A)\sqrt n}{s_{\min}}+\frac{\|b\|_2}{\mu_{\min}},\qquad
\lambda_S=\frac{s_{\min}}{2+\bar g^2/\rho}.
\]
Then, for every $k\le K_\epsilon$ and every iteration $\ell$ of Algorithm~\ref{Newton_algo}, it holds $\|\nabla\varphi_k(y_k)\|_2\le\bar g$,
$S_{k,\ell}\succeq\lambda_SI$ and
\begin{equation}\label{Mmin}
\|M_{k,\ell}\|_2\le\lambda^M_{\max}:=\frac{\sigma_{\max}^2(\bm A)}{\lambda_S^2}.
\end{equation}
\end{lemma}

\begin{proof}
Since $\yy_{k}=y_k$, we have $\nabla\varphi_k(y_k)=\mathcal A(S_k^{-1})-b/\mu_k$. Moreover, by \eqref{Smin},
\[
\|\mathcal A(S_k^{-1})\|_2\le\sigma_{\max}(\bm A)\,\|S_k^{-1}\|_F\le\frac{\sigma_{\max}(\bm A)\sqrt n}{s_{\min}},
\]
and $\mu_k\ge\mu_{\min}$. Hence $\|\nabla\varphi_k(y_k)\|_2\le\bar g$. The inner iterates belong to $\mathcal L_k$ (Lemma~\ref{lemma:compactL}), so that
Lemma~\ref{lem:inner} and \eqref{Smin} give $S_{k,\ell}\succeq\lambda_SI$. Finally, \eqref{Mmin} follows from the definition
\eqref{eq:defM} of $M_{k,\ell}$.
\end{proof}

Notice that by definition of $\mu_{k}$ in Algorithm \ref{dual_algo}, we have that
\begin{equation}\label{boundT}
    K_\epsilon{}={}\max\left\{0,\ \left\lceil \frac{\ln(\mu_0/\epsilon)}{|\ln\sigma|}\right\rceil\right\}=:\overline K_\epsilon.
\end{equation}
Moreover, by Theorem \ref{lemma:Newtoncomplexity} and Lemma~\ref{lem:uniformk}, we have that for every $k\in\{0,\dots,K_\epsilon\}$
\begin{equation}\label{boundK}
 \bar\ell_k\le\max\Big\{0,\ \left\lceil 2\max \left [\ln\left(\frac{1+\vartheta_{\max}}{\sqrt{\rho}}\frac{\bar g}{\tau_{\min}}\right), \ln \left (\frac{\bar g}{\kappa_g\tau_{\min}} \right) \right ]|\ln(\bar q)|^{-1} \right\rceil\Big\}   =:\overline L,
\end{equation}
where $\bar q = 1-c\,\bar\alpha(1-\vartheta_{\max})$, and, in analogy with \eqref{alphaunif},
\[
\bar\alpha=\frac12\min\left\{1,\ \frac{\bar\beta}{2},\ \frac{(1-c)(1-\vartheta_{\max})}{\bar\Theta\,\bar g}\right\},\qquad
\bar\beta=\frac{\sqrt\rho}{(1+\vartheta_{\max})\,\bar g},\qquad
\bar\Theta=\frac{3\sqrt{\lambda^M_{\max}}\,(1+\vartheta_{\max})^2}{\rho}.
\]
Indeed, the proofs of Lemma~\ref{lemma:uniform} and Theorem~\ref{lemma:Newtoncomplexity} remain valid if
$\lambda^M_{\max,k}$ and $\|\nabla\varphi_{k}(y_{k,0})\|_2$ are replaced by the upper bounds $\lambda^M_{\max}$ and $\bar g$.

The following lemma provides a bound in expectation to the total number of RNys-PCG iterations.
\begin{lemma}\label{lemma:totalCG}
    Let Assumption~\ref{ass:main}  and the Assumptions in Lemma \ref{nys_lemma2} hold. 
    Then
    \begin{equation}\label{eq:totalCG}
        \mathbb{E}\left[\sum_{k=0}^{K_\epsilon}\sum_{\ell=0}^{\bar\ell_k} I_{k,\ell}\right]
        \le(\overline K_\epsilon+1)(\overline L+1)\Big[(1-\zeta)\min\{m,\bar J\}+\zeta m\Big],
    \end{equation}
    where
    \[
    \bar J=\left\lceil\log_2\Big(\frac{\bar C_\rho}{\vartheta_{\min}}\Big)\right\rceil,\qquad
    \bar C_\rho=4\sqrt 2 \sqrt{\frac{\lambda^M_{\max}+\rho}{\rho}} .
    \]
\end{lemma}
\begin{proof}
We know that $I_{k,\ell}\leq m$ always (in exact arithmetic). Moreover,
by Lemma \ref{nys_lemma2} and \ref{lem:uniformk}  we have that, conditionally on the previous iterations, with probability at least $1-\zeta$
\[
I_{k,\ell}\leq \min\{m, \bar J\}.
\]
This implies
    \begin{equation}\label{eq42}
        \mathbb{E}[I_{k,\ell}] \leq (1-\zeta) \min\{m,\bar J\} +\zeta m.
    \end{equation}
    Therefore, by \eqref{boundT}, \eqref{boundK} and the linearity of the expected value, we have the following inequality (where we set $I_{k,\ell}=0$ for every $\ell>\bar\ell_k$):
      \begin{equation}\label{eq43}
        \begin{aligned}
            \mathbb{E}\left[\sum_{k=0}^{K_\epsilon}\sum_{\ell=0}^{\bar\ell_k} I_{k,\ell}\right] &{}={}
            \sum_{k=0}^{ \overline K_\epsilon}\sum_{\ell=0}^{\overline L} \mathbb{E}[I_{k,\ell}]\leq \sum_{k=0}^{\overline K_\epsilon}\sum_{\ell=0}^{\overline L}\Big((1-\zeta)\min\{m,\bar J\}+\zeta m\Big),
        \end{aligned}
    \end{equation}
and this yields \eqref{eq:totalCG}.
\end{proof}

\paragraph{Remark.} In \eqref{Smin}--\eqref{Mmin} we have $s_{\min}$ of order $\epsilon$, $\bar g=\mathcal O(\epsilon^{-1})$,
$\lambda_S$ of order $\epsilon^3$ and $\lambda^M_{\max}=\mathcal O(\epsilon^{-6})$ as $\epsilon\to0$. Therefore
$\bar J=\mathcal O(\ln(1/\epsilon))$ and $\overline K_\epsilon=\mathcal O(\ln(1/\epsilon))$, while
$\bar\alpha$ is of order $\epsilon^4$ and $\overline L=\mathcal O(\epsilon^{-4}\ln(1/\epsilon))$. These are worst-case estimates.
Note also that the term $\zeta m$ in \eqref{eq:totalCG} does not dominate if $\zeta\le\bar J/m$.

Let $E_{t}$ denote the event that the Nystr\"om PCG method at the $t$-th Newton iteration, where $t=0,1,\ldots$ counts all the Newton iterations performed during the whole run of Algorithm~\ref{dual_algo}, satisfies the residual condition \eqref{ineq-res} within the number of iterations specified in \eqref{pcg-iter}.
Let us consider the scenario where the sketch size is such that the event $E_{t}$ holds with increasing  probability, i.e., with probability at least $1-\zeta_{t}=1-\frac{1}{(t+2)^4}$.
Then, the probability that the event $E_{t}$ holds for all Newton iterations is greater than $0.9$.

\begin{theorem}\label{teo:highprob}
 Let the assumptions of Lemma~\ref{lemma:bounds} hold at every outer iteration and assume that the sketch size at the $t$-th Newton iteration of the \name{}--RNys algorithm is taken to be
    \[s_{t}\geq 8\Big(\sqrt{d_{\mathrm{eff}}(M_{\rho,k,\ell})} + \sqrt{8\ln(16/\zeta_{t})}\Big)^2,\]
    with $\zeta_{t}=\frac{1}{(t+2)^4}$ (or $s_t=m$ if the right-hand side exceeds $m$), and $p=0$, where $t=t(k,\ell)$ is the counter of Newton iteration $\ell$ of outer iteration $k$. Let $C_{\rho,k}$ be given in Lemma \ref{nys_lemma2}, where $k$ is the current outer iteration.
     Then with probability at least $ 0.9$, the Nystr\"om PCG Algorithm runs at most
     $$
     j_{k,\ell} =\left \lceil\frac{\ln\left(\frac{ C_{\rho,k}}{\vartheta_{k,\ell}}\right)}{\ln(2)}\right \rceil
     $$
     iterations in each Newton iteration $\ell$ of each outer iteration $k$ of the \name{}--RNys algorithm. Under Assumption~\ref{ass:main}, $j_{k,\ell}\le\bar J$ for every $k$ and $\ell$, with $\bar J$ given in Lemma~\ref{lemma:totalCG}.
\end{theorem}
\begin{proof}
Since, whatever the previous iterations,
\[
\mathbb{P}(E_{t}^c)\leq \zeta_{t}
=\frac{1}{(t+2)^4},
\]
the union bound gives
\[ 
\mathbb{P}\left(\bigcap_{t=0}^{\infty}E_{t}\right)
\geq 1-\sum_{t=0}^{\infty}\mathbb{P}(E_{t}^c)
\geq 1-\sum_{t=0}^{\infty}\frac{1}{(t+2)^4}
= 1-\left(\frac{\pi^4}{90}-1\right)>0.9 .
\]
(where $E_t$ is understood to be the sure event if the $t$-th Newton iteration is not performed),
and the thesis holds. 
Finally, under Assumption~\ref{ass:main}, the proof of Lemma~\ref{nys_lemma2} only uses
$\|M_{k,\ell}\|_2\le\lambda^M_{\max,k}$, so by Lemma~\ref{lem:uniformk} it holds with $\lambda^M_{\max}$ in place of $\lambda^M_{\max,k}$.
Hence $C_{\rho,k}\le\bar C_\rho$ and, since $\vartheta_{k,\ell}\ge\vartheta_{\min}$, we obtain $j_{k,\ell}\le\bar J$ for all $k$ and $\ell$.
\end{proof}

\section{Numerical Experiments}\label{sec:numerical}
In this section, we assess the performance of the proposed \name{} algorithm through numerical experiments on two benchmark classes of sparse SDP problems, namely, the maximum cut and matrix completion problems. In particular, we equipped \name{} with both the PC preconditioner (\name-PC) following  \cite{bellavia2019inexact} and the Randomized \Nys{} preconditioner (\name-RNys) as described in Section \ref{sec:RNys-\name{}}.  The proposed method is compared with  the inexact dual logarithmic barrier algorithm proposed in \cite{bellavia2019inexact} (\namei)\footnote{The algorithm describing \namei{} can be retrieved from Algorithms \ref{dual_algo}-\ref{Newton_algo} by setting $\delta_k=0$.}.

The performance of these methods is evaluated in terms of total number of Newton iterations along the IP process  (Total Newton IT), average CG iterations (Avg. CG IT.), primal feasibility residual $\|\mathcal{A}(X)-b\|_2$, and total elapsed CPU time in seconds (Total Time (s)). Particular focus is placed on assessing the efficacy of the employed preconditioners.

All numerical experiments are performed in
\textsc{MATLAB} R2026a on an  \textsc{Intel(R)} Ultra 9 processor with \textsc{128GB DDR5 RAM}. 
\footnote{The MATLAB implementation of the randomized Nystr\"om preconditioner has been retrieved from the Julia implementation available at \url{https://github.com/tjdiamandis/RandomizedPreconditioners.jl}.}

\paragraph{Implementation details.}
The implementation of \name{} follows Algorithms \ref{dual_algo}-\ref{Newton_algo}.
Inspired by the implementation of \namei{}, in all iterations except for the last one, the Newton process was stopped whenever a full Newton step is taken, i.e., $\alpha_{k,\ell}=1,$ and $\delta(S_{k,\ell}, \mu_k)\leq \tau_k$, $\|\xi_{k,\ell}\|\le \kappa_g \tau_k$ with $\tau_k=0.5$ and $\kappa_g=1$. On the other hand, in the last IP iteration, we used $\tau_k = 10^{-5}$ and  $\kappa_g=10^4$. This choice is driven by the requirement of recovering primal feasibility at the end of the interior-point iterations, necessitating small values of $\tau_k$ alongside small values for $\mu_k$ and $\delta_k$.
Also, the inexactness tolerance is chosen constant as $\vartheta_{k,\ell}=10^{-3}$.
The CG solver is terminated when the relative
residual satisfies the prescribed tolerance, or when the maximum number
of iterations \(100\) is reached. In the latter case, the best CG iterate
available at termination is used to continue the outer algorithm. This iteration limit is imposed to avoid excessive computational costs
in the inner linear solve and to ensure that the subsequent Newton
iterations can proceed efficiently. Since in our test set the matrix $C$ is positive definite,
an initial dual feasible starting pair $(y_0, S_0)$ is taken as $y_0=0$ and $S_0=C.$

The \RNys preconditioner is constructed using the randomized Nystr\"om approximation
of \cite[Algorithm~16]{Tropp2020randomized}, \cite{tropp2017fixed} and the
corresponding inverse preconditioner is applied as a linear operator. A fixed sketch size is employed, i.e.,
$s_{k,\ell}=s$, throughout all Newton iterations, in all numerical
experiments. We note that the sketch size
should be sufficiently large to capture the effective dimension of the
matrix; otherwise, the \RNys approximation may deteriorate and the
resulting PCG iteration may fail to converge.  But in practice, values of  $s$
much smaller than the effective dimension yield very good CG convergence behaviour, see e.g. \cite{chu2026randomized}.
For the \RNys preconditioner, we use a target rank $s$
with an oversampling parameter $p=5$, resulting in a sketch dimension
$s+p=s+5$. The additional $5$ columns are used to improve the quality and
numerical robustness of the randomized low-rank approximation. For the PC preconditioner, we use $30\%$ and $10\%$ of the columns of $M_{k,\ell}$ for the maximum cut and matrix completion problems, respectively, following \cite{bellavia2019inexact}.

In our numerical experiments, the Schur complement matrix $M_{k,\ell}$ is explicitly formed and
stored, and the sketch matrix $Y_{k,\ell}=M_{k,\ell}\Omega_{k,\ell}$ is computed using standard
matrix--matrix multiplication. In practice, however, the proposed approach can be implemented in a
matrix-free manner, without explicitly forming or storing $M_{k,\ell}$, by exploiting the low-rank
structure of the constraint matrices of the max-cut and matrix completion test problems, that is,
the matrices $A_i$ have the form $A_i=\sum_{r=1}^{p_i}\alpha_{i,r}v_{i,r}v_{i,r}^{T}$ for some
scalars $\alpha_{i,r}$ and vectors $v_{i,r}$, see \cite[Algorithms 6,\,7]{bellavia2019inexact}.
Analogously, since the construction of the \RNys preconditioner only requires matrix-vector
products with $M_{k,\ell}$, it can be carried out matrix-free as in
\cite{chu2026randomized,frangella2023randomized}.

Finally, the PC preconditioner can also be applied implicitly as in
\cite{bellavia2013matrix, bellavia2019inexact}, although it is explicitly formed in the experiments
of this section. Its construction \cite{bellavia2013matrix, gondzio2012matrix} requires access to
the complete diagonal of $M_{k,\ell}$ and costs
$\mathcal{O}\big(mT_{M}+m(T_{M_{2,1}}+q^{2})\big)$, where $q$ is the number of
columns of $M_{k,\ell}$ used to build PC and $T_{M_{2,1}}$ is the cost of a matvec with the
$(2,1)$ block of $M_{k,\ell}$ in the corresponding partition. In contrast, the \RNys
preconditioner does not need the diagonal of $M_{k,\ell}$ and costs only
$\mathcal{O}\big((s+p)T_{M}+m(s+p)^{2}\big)$ (see Section~\ref{subsec:RNys-\name{}}),
which makes it particularly attractive in matrix-free settings.

\subsection{Experiments on maximum cut test problems}
The maximum cut (Max-Cut) problem seeks a partition of the vertices of a weighted graph into two disjoint subsets such that the total weight of the edges crossing the partition is maximized.
We consider a standard SDP relaxation of the Max-Cut problem, see, e.g., \cite{todd2001semidefinite}, given by the following primal problem
\begin{align}
\begin{array}{ll}
\displaystyle \min_{X} & C \bullet X \\[1ex]
\text{s.t.} & \mathrm{diag}(X)=\mathbf{e},\\
& X \succeq 0,
\end{array}
\end{align}
where \(C\) is the cost matrix determined by the weighted adjacency matrix of the graph. The constraint matrices $A_i$ are given by $A_i=\bm{e}_i\bm{e}_i^T,$ for $i=1,2,\ldots,m$. Here $\bm{e}_i\in \mathbb R^{m}$ denotes the vector whose $i^{th}$ entry is $1$ and rest are zero.  The matrix $M_{k,\ell}$ and the vector $\mathcal{A}(S_{k,\ell}^{-1})$ take the simplified form
\[M_{k,\ell} = S_{k,\ell}^{-1}\circ S_{k,\ell}^{-1} ~\text{and}~ \mathcal{A}(S_{k,\ell}^{-1})= \mathrm{diag}(S_{k,\ell}^{-1}),\]
where $\circ$ denotes the Hadamard (entrywise) product.

\begin{figure}[ht]
    \centering
    \begin{subfigure}[b]{0.35\linewidth}
        \centering
        \includegraphics[width=\linewidth]{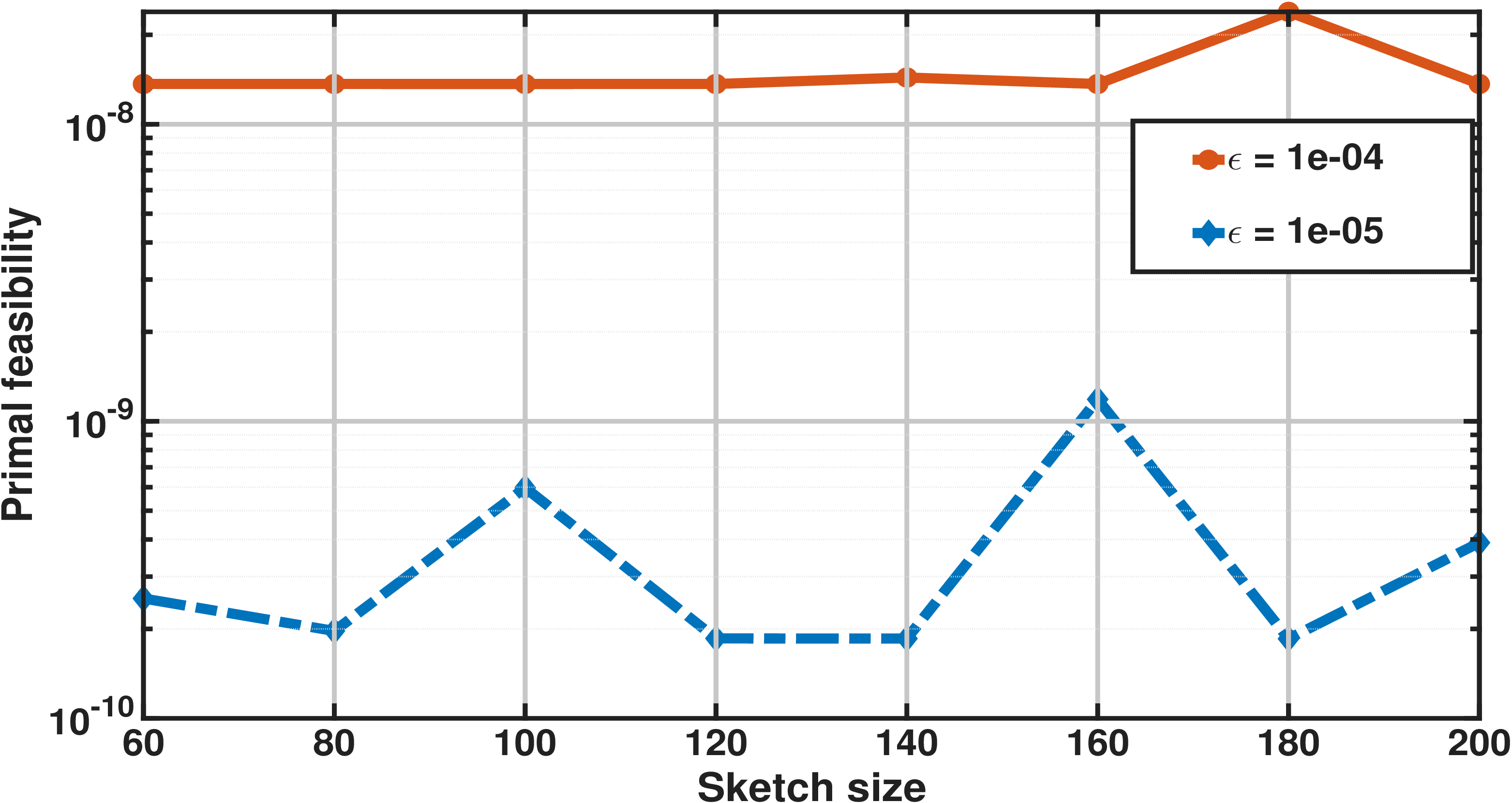}
        \caption{Primal feasibility}
        \label{fig:primal_05_05}
    \end{subfigure}
    \begin{subfigure}[b]{0.34\linewidth}
        \centering
        \includegraphics[width=\linewidth]{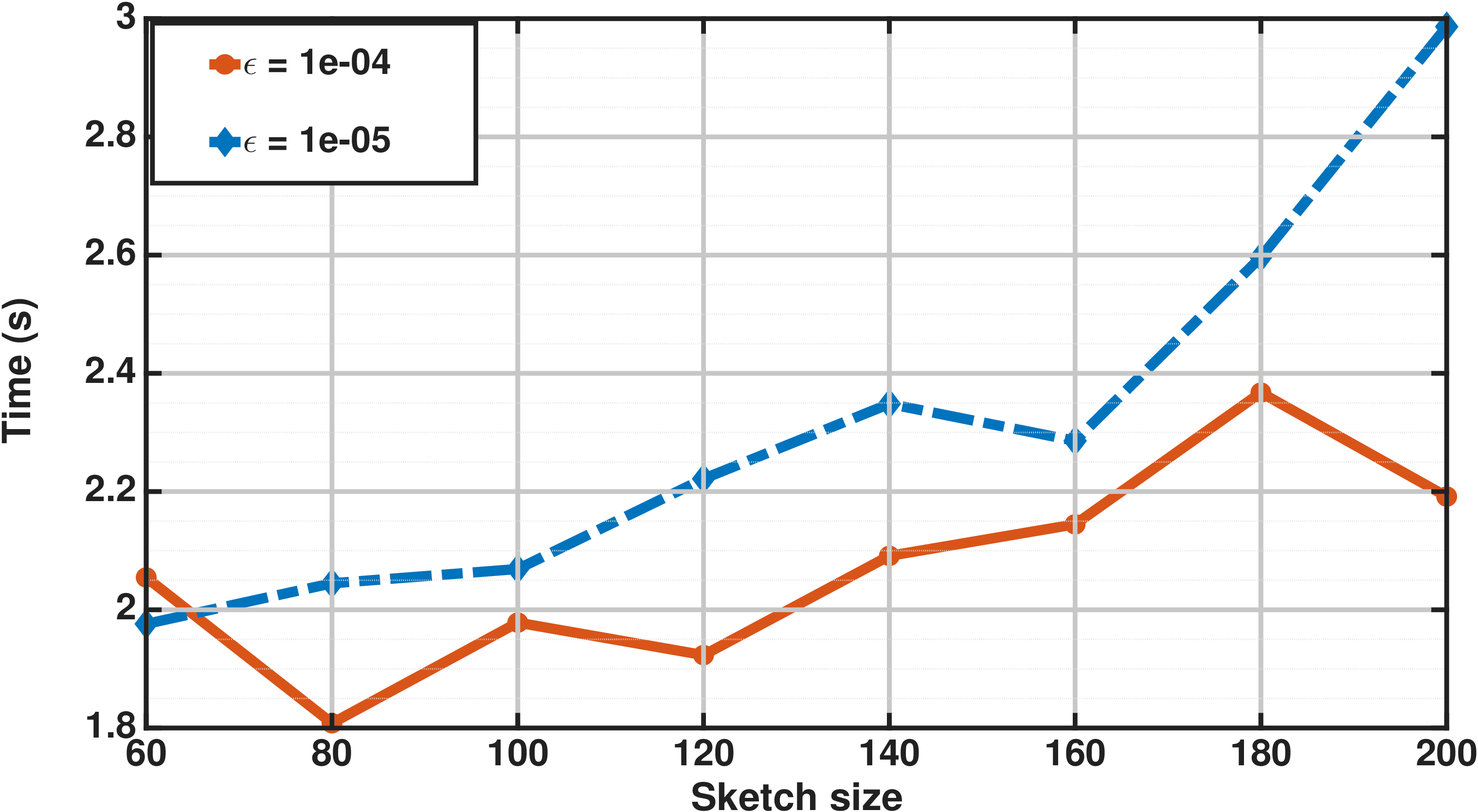}
        \caption{Computational time}
        \label{fig:time_04_05}
    \end{subfigure}
    \hfill

    \begin{subfigure}[b]{0.34\linewidth}
        \centering
        \includegraphics[width=\linewidth]{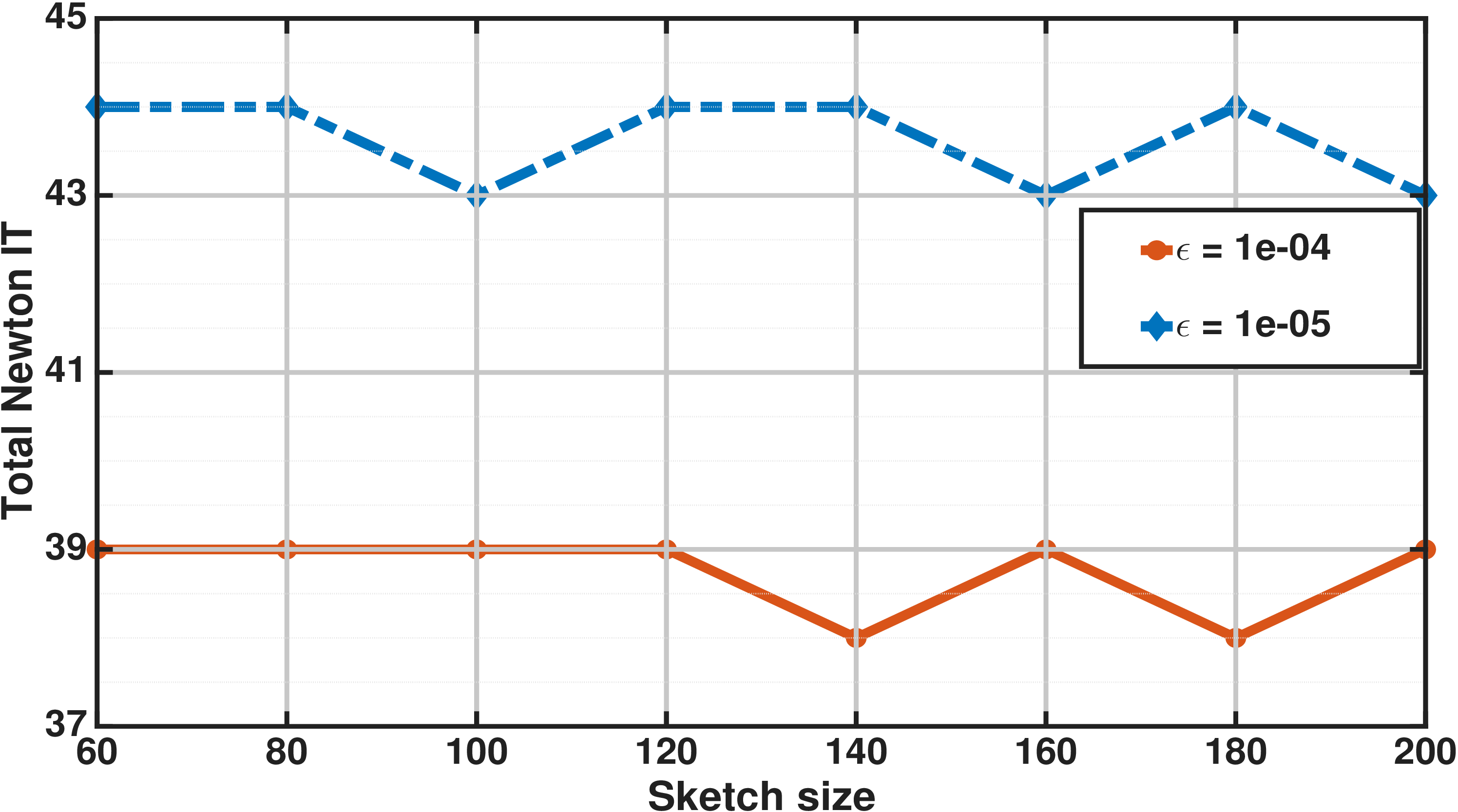}
        \caption{Total Newton iterations}
        \label{fig:new_tot_04_05}
    \end{subfigure}
    \begin{subfigure}[b]{0.35\linewidth}
        \centering
        \includegraphics[width=\linewidth]{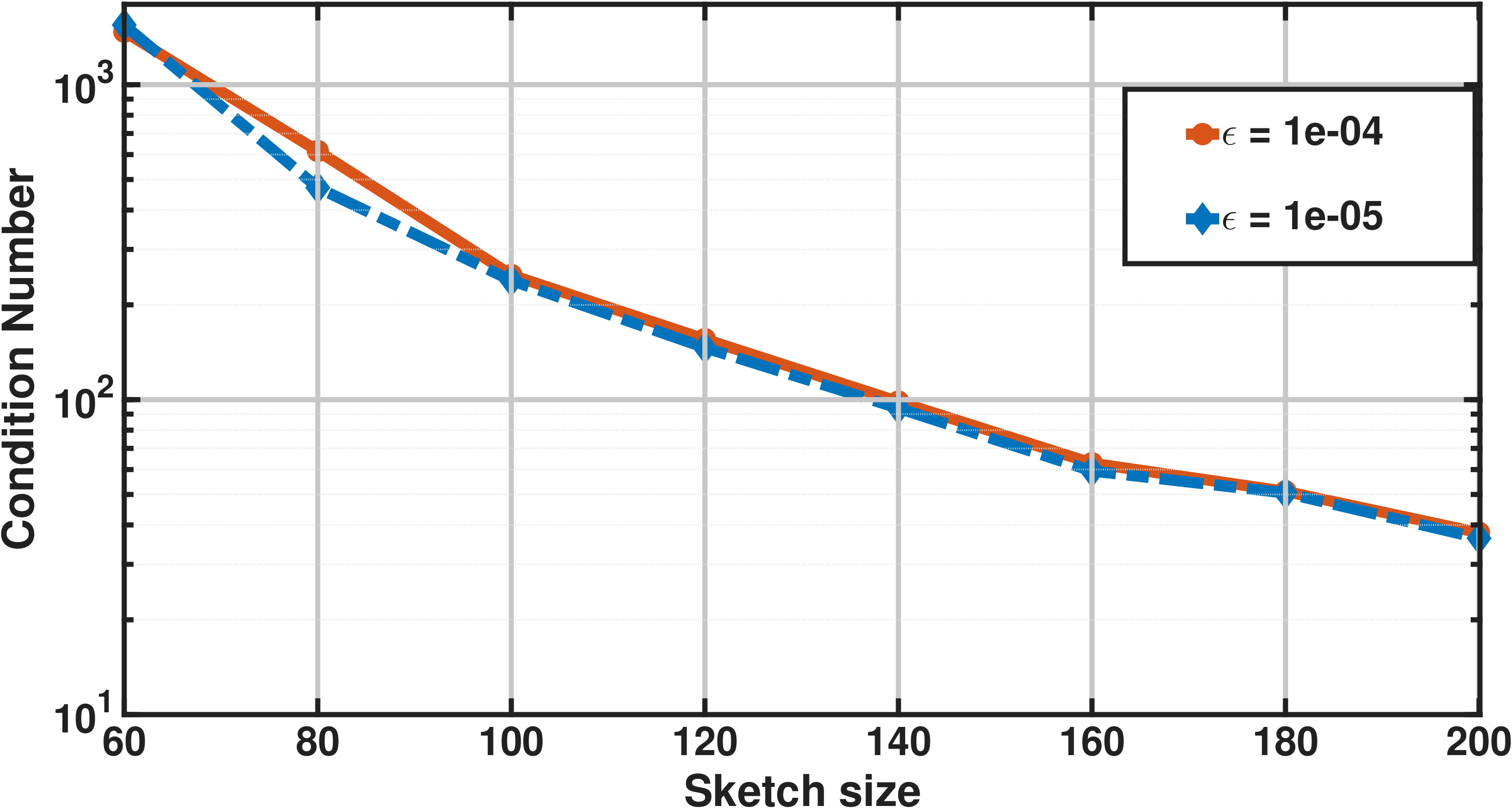}
        \caption{Condition number}
        \label{fig:cond_04_05}
    \end{subfigure}
    \caption{Effect of sketch size on primal feasibility, computational time, total Newton iterations and condition number for the  RIDLB--RNys method with $\epsilon=10^{-4}$ (orange line) and $10^{-5}$ (blue line).}
    \label{fig:sketch_comparision_maxcut}
\end{figure}

The numerical experiments are conducted on a collection of random graph instances from the GSet benchmark suite in the University of Florida Sparse Matrix Collection \cite{davis2011university}. Specifically, we consider seven toroidal graph instances, namely \texttt{G11}, \texttt{G48}, \texttt{G57}, \texttt{G62}, \texttt{G65},  \texttt{G66} and \texttt{G67}, whose problem sizes range from \(m=800\) to \(m=10,000\). The sketch size $s$ is selected to achieve the best performance while maintaining it as a small fraction of the problem dimension $m$, with $s$ ranging from approximately $\PK{5}\%$ to $10\%$ of $m$, as reported in Table~\ref{tab:maxcut_metrices}.
In fact we observed that \name{}-RNys is not highly sensitive to variations in the sketch size in the \RNys preconditioner (the effect of the sketch size on the computational performance is further illustrated in Figure~\ref{fig:sketch_comparision_maxcut}).

\begin{table}[ht]
\centering
\caption{Max-Cut test problems: dimension $m$ and sketch size $s$.}
\label{tab:maxcut_metrices}
\begin{tabular}{lccccccc}
\toprule
Problem & G11 & G48 & G57 & G62 & G65 & G66 & G67\\
\midrule
$m$     & 800 & 3000 & 5000 & 7000 & 8000 & 9000 & 10000\\
$s$ & 80  & 200  & 400  & 400  & 400  & 800  & 800\\
\bottomrule
\end{tabular}
\end{table}

We ran the experiments setting $\epsilon =10^{-5}$, $\sigma=0.1,$ and $\nu= 0.1$ and  the initial parameter $\mu_0=1$ and $\delta_0=0.01$ ($\rho_k = 0.01$ is constant) in Algorithm \ref{dual_algo}.

Table~\ref{tab_maxcut1} summarizes the numerical results obtained by  \name{}--RNys, \name{}--PC, and  \namei{}--PC for the selected Max-Cut instances.

\begin{table}[ht!]
\centering
\caption{Comparison of the proposed  \name{}--RNys method, \name{}-PC, and  \namei{}--PC for the max-cut problem: total number of Newton iterations along the IP process  (Total Newton IT), average CG iterations (Avg. CG IT), primal feasibility residual $\|\mathcal{A}(X)-b\|_2$, and total elapsed CPU time in seconds (Total Time (s)).}
\label{tab:gset}
\renewcommand{\arraystretch}{1.2}
\setlength{\tabcolsep}{5pt}
\resizebox{15cm}{!}{
\begin{tabular}{llcccc}
\toprule
\textbf{Test} & \textbf{Method} &
\textbf{Total Newton IT} &
\textbf{Avg. CG IT} &
\textbf{Total Time (s)} &
$\|\mathcal A(X)-b\|_2$  \\
\midrule

\multirow{3}{*}{G11}
&  \namei{}--PC  &45 &30.4 &$2.423\mathrm{e}+00$ & $2.422\mathrm{e}-09$  \\[1ex]
& \name{}-PC & 45 & 29.9 & $2.461\mathrm{e}+00$ & $2.669\mathrm{e}-10$ \\[1ex]
&  \name{}--RNys  & 44 & 20.6 & $2.634\mathrm{e}+00$ &  $1.876\mathrm{e}-10$ \\[1ex]

\midrule

\multirow{3}{*}{G48}
&  \namei{}--PC &33 &6.3 & $2.894\mathrm{e}+01$ & $2.096\mathrm{e}-10$  \\[1ex]
 & \name{}-PC & 32 & 6.4 & $2.760\mathrm{e}{+01}$ & $4.784\mathrm{e}-10$ \\[1ex]
&  \name{}--RNys & 32 &4.4 & $2.230\mathrm{e}+01$ &$7.698\mathrm{e}-09$ \\[1ex]

\midrule

\multirow{3}{*}{G57}
&  \namei{}--PC &48 &40.1 & $1.593e + 02$ & $1.755e -10$ \\[1ex]
& \name{}-PC & 48 & 39.5 & $1.572\mathrm{e}+02$ & $2.752\mathrm{e}-10$ \\[1ex]
&  \name{}--RNys & 46 &22.9 & $9.145\mathrm{e}+01$ & $3.149e-08$  \\[1ex]

\midrule

\multirow{3}{*}{G62}
&  \namei{}--PC &53 &44.4& $4.037\mathrm{e}+02$ & $4.197\mathrm{e}-10$\\[1ex]
& \name{}-PC & 53 & 43.0 & $3.902\mathrm{e}+02$ & $1.116\mathrm{e}-09$ \\[1ex]
&  \name{}--RNys  &  47 & 30.5 & $1.952\mathrm{e}+02$ & $2.111\mathrm{e}-09$  \\[1ex]

\midrule

\multirow{3}{*}{G65}
&  \namei{}--PC &54 &42.3 & $5.644\mathrm{e}+02$ & $3.107\mathrm{e}-09$ \\[1ex]
& \name{}-PC & 54 & 40.7 & $5.504\mathrm{e}+02$ & $1.800\mathrm{e}-09$ \\[1ex]
&  \name{}--RNys  &49 &37.3 & $2.707\mathrm{e}+02$ & $3.593\mathrm{e}-09$  \\[1ex]

\midrule

\multirow{3}{*}{G66}
&  \namei{}--PC &$52$ &$47.6$ & $7.538\mathrm{e}+02$  &$1.110\mathrm{e}-09$ \\[1ex]
& \name{}-PC & 54 & 43.9 & $7.799\mathrm{e}+02$ & $1.158\mathrm{e}-09$ \\[1ex]
&  \name{}--RNys &$50$ &21.8 & $3.805\mathrm{e}+02$   &$4.421\mathrm{e}-10$ \\[1ex]

\midrule
\multirow{3}{*}{G67}
&  \namei{}--PC &$51$ &$49.8$ & $9.862\mathrm{e}+02$  &$1.253\mathrm{e}-09$ \\[1ex]
& \name{}-PC & 52 & 48.4 & $9.994\mathrm{e}+02$ & $1.386\mathrm{e}-09$ \\[1ex]
&  \name{}--RNys &52&46.6 & $4.446\mathrm{e}+02$   &$3.891\mathrm{e}-10$ \\[1ex]

\bottomrule
\end{tabular}
}
\label{tab_maxcut1}
\end{table}

\begin{table}[ht]
\centering
\caption{Comparison of relative residual $\|r_{k,\ell}\|_2/\|\xi_{k,\ell}\|_2$ and number of CG iterations for different CG solvers at the Newton iterations $\ell$ of the last outer iteration (the symbol `*' means that PCG failed to reach the required accuracy).}
\label{tab:cg_comparison}
\resizebox{14cm}{!}{
\begin{tabular}{c|cc|cc|cc|cc}
\toprule
\multirow{2}{*}{
$\ell$
}
& \multicolumn{2}{c|}{\namei{}-PC } & \multicolumn{2}{c|}{\name{}-unprec}
& \multicolumn{2}{c|}{\name{}-PC}
& \multicolumn{2}{c}{\name{}-RNys } \\[1ex]
\cline{2-9}
\rule{0pt}{3ex}
 & IT & $\|r_{k,\ell}\|/\|\xi_{k,\ell}\|_2$
& IT& $\|r_{k,\ell}\|/\|\xi_{k,\ell}\|_2$
& IT& $\|r_{k,\ell}\|/\|\xi_{k,\ell}\|_2$
& IT& $\|r_{k,\ell}\|/\|\xi_{k,\ell}\|_2$ \\[1ex]
\midrule
1  &  13  & $3.88\mathrm{e}-04 $  & * & $3.00\mathrm{e}-03$ &  6 & $7.14\mathrm{e}-04$  &3   & $8.47\mathrm{e}-04 $\\[1ex]
2  &  5  & $8.06\mathrm{e}-04 $   & * &$2.22\mathrm{e}-03$ & 12  & $5.54\mathrm{e}-04$ &16   & $4.99\mathrm{e}-04 $\\[1ex]
3  &  31   & $2.10\mathrm{e}-04 $  & * & $1.13\mathrm{e}-02$ &  18 & $1.75\mathrm{e}-04$  &13  & $9.65\mathrm{e}-04 $ \\[1ex]
4  &  19  & $9.44\mathrm{e}-04$  & * &  $2.95\mathrm{e}-02$  & 18 & $7.26\mathrm{e}-04$  & 29   & $4.61\mathrm{e}-04 $  \\[1ex]
5  &  72  & $9.16\mathrm{e}-04 $  & * & $1.49\mathrm{e}-01$ & 54 & $4.51\mathrm{e}-04$ &40 & $4.12\mathrm{e}-04 $  \\[1ex]
6  &  24  & $9.92\mathrm{e}-04$  & * & $3.18\mathrm{e}-01$ &  42 & $3.71\mathrm{e}-04$ &53  & $9.92\mathrm{e}-04 $ \\[1ex]
7&  *& $ 3.58\mathrm{e}-03 $   &  *&$4.37\mathrm{e}-01$ & 99 & $9.34\mathrm{e}-04$ &52& $6.33\mathrm{e}-04$ \\[1ex]
8 &  * & $2.30\mathrm{e}-03 $  &* & $7.88\mathrm{e}-01$&  $*$& $2.19\mathrm{e}-03$  &-- & --\\[1ex]
 9&  *  & $3.93\mathrm{e}-03$& *& $5.46\mathrm{e}-01$&$*$& $1.46\mathrm{e}-03$    &  --& -- \\[1ex]
  10&  --  & --&$*$& $1.00\mathrm{e}+00$&--&--    &  --& -- \\[1ex]
 \bottomrule
\end{tabular}}
\end{table}

The results in Table~\ref{tab_maxcut1} show that the proposed
\name{}--RNys method consistently achieves lower computational time, except for the smallest instance \texttt{G11}, while
maintaining primal feasibility residuals of comparable magnitude. It also requires
fewer Newton iterations than \name{}--PC across all test instances, except \texttt{G67} {and \texttt{G48}}, where the two counts coincide.

The computational advantage becomes more significant for larger problems.
Compared with \name{}--PC, \name{}--RNys reduces the total computational time
by approximately $19.20\%$--$55.51\%$ for \texttt{G48}--\texttt{G67}, while the reduction relative to
\namei{}--PC  up to $54.9\%$. This improvement is mainly
attributed to the reduction in CG iterations achieved by the randomized Nystr\"om
preconditioner. For instance, substantial reductions in average CG
iterations are observed for \texttt{G48}, \texttt{G57}, \texttt{G62}, and \texttt{G66}. Although the reduction
is less pronounced for \texttt{G65} and G67, \name{}--RNys still attains the lowest total
computational time. These results demonstrate that the \name{}--RNys method achieves improved
computational performance with a relatively small sketch size,
owing to the reduction in the number of inner CG iterations.

Table~\ref{tab:cg_comparison} compares the relative residuals and iteration counts of the (P)CG method during the last outer Newton iteration of the \name{} and \namei{} methods varying the preconditioner or without using the preconditioner. The results show that the unregularized method \namei{} deteriorates as the inner Newton iteration progresses. Indeed PCG within \namei{}--PC satisfies the prescribed tolerance of $\vartheta_{k,\ell} = 10^{-3}$ up to $\ell=6$ but fails at $\ell=7,8,9$ (`*' in Table~\ref{tab:cg_comparison}). The unpreconditioned CG within \name{} (\name{}-unprec in Table \ref{tab:cg_comparison}) fails to attain the tolerance throughout. 
In \name{}--PC, PCG improves convergence and satisfies the tolerance up to $\ell=7$, but fails at the final two iterations. In contrast, PCG in \name{}--RNys satisfies the prescribed tolerance for all $\ell$ and requires substantially fewer iterations than \name{}-PC in the later Newton steps. These results demonstrate the effectiveness and robustness of the \RNys preconditioner for the increasingly ill-conditioned inner linear systems arising as $\mu_k$ becomes small.

\begin{figure}[ht]
    \centering
    \begin{subfigure}[b]{0.42\linewidth}
        \centering
        \includegraphics[
            width=\linewidth,
            height=4.5cm,
            keepaspectratio=false
        ]{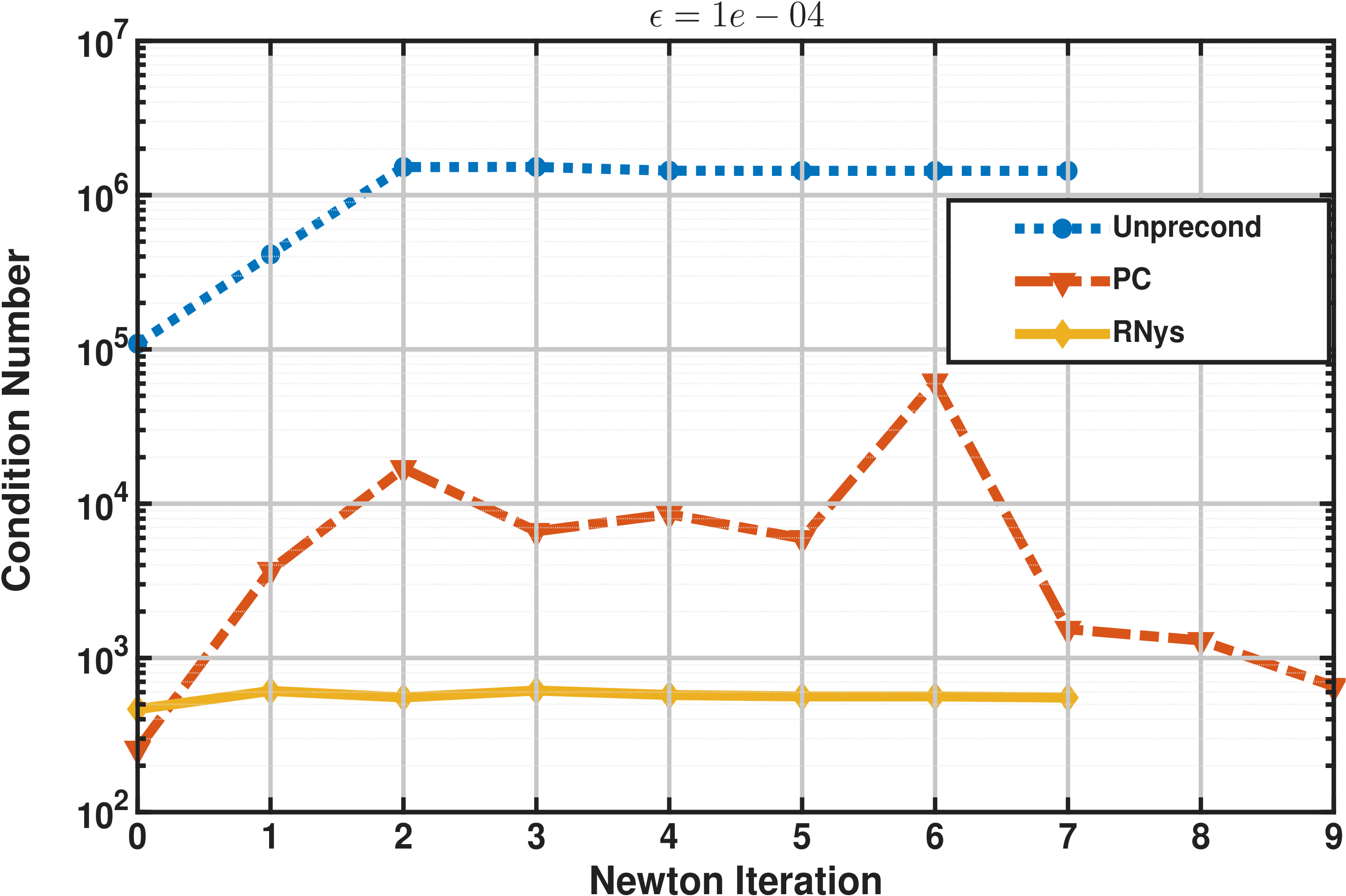}
        \caption{$\epsilon=10^{-4}$}
        \label{fig:primal}
    \end{subfigure}
   \hspace{0.02\linewidth}
    \begin{subfigure}[b]{0.42\linewidth}
        \centering
        \includegraphics[
            width=\linewidth,
            height=4.5cm,
            keepaspectratio=false
        ]{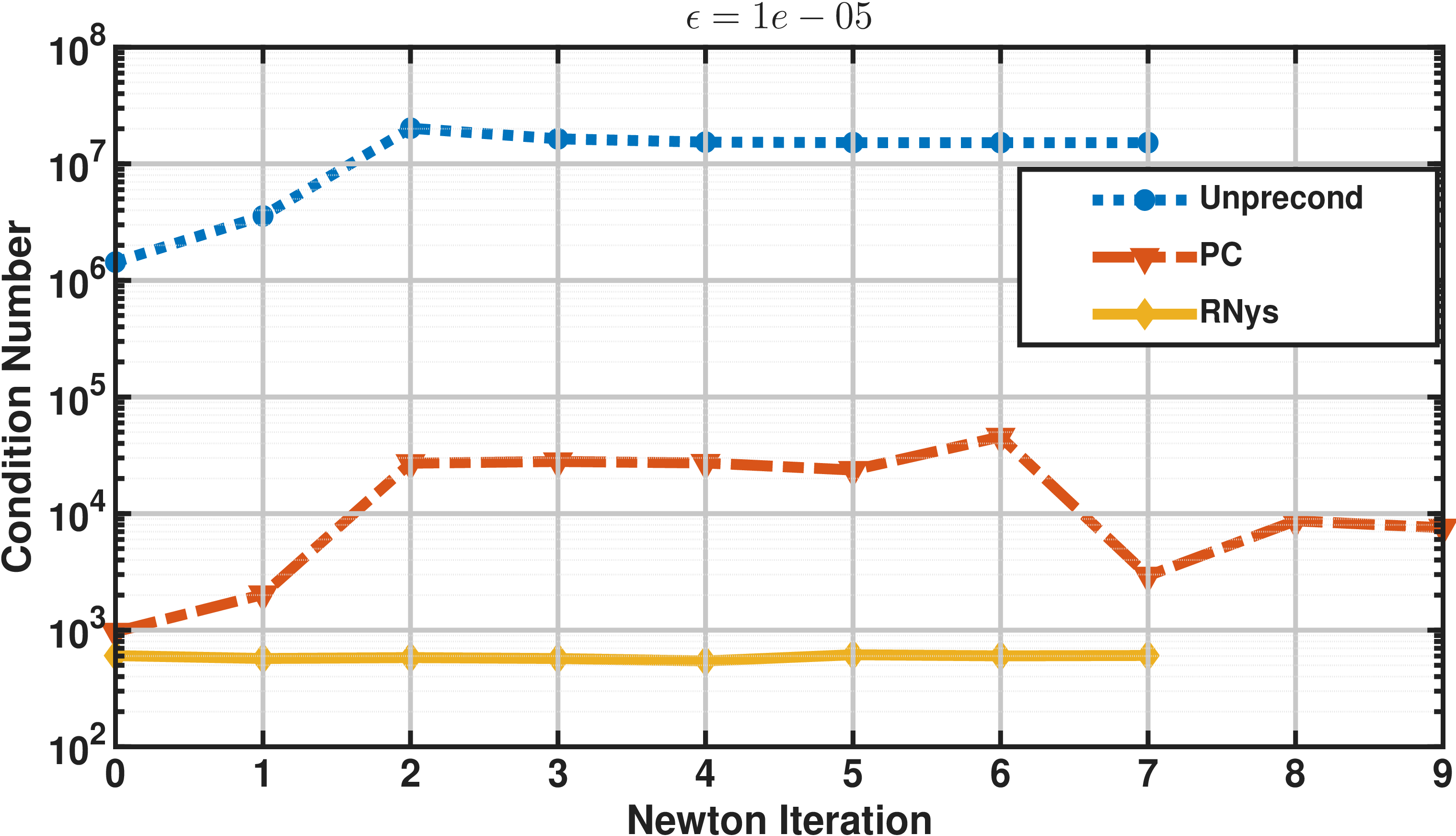}
        \caption{$\epsilon=10^{-5}$}
        \label{fig:time}
    \end{subfigure}

    \caption{Condition number comparison for the unpreconditioned matrix (blue line), PC preconditioned matrix (orange line), and RNys preconditioned matrix (yellow line) for  \texttt{G11}.}
    \label{fig:cond_num}
\end{figure}

Figure~\ref{fig:cond_num} compares the condition numbers of the unpreconditioned matrix $M_{k,\ell}+\rho_{k} I$, the PC-preconditioned matrix, and the RNys-preconditioned matrix at the last outer iteration for $\epsilon=10^{-4}$ and $\epsilon=10^{-5}$. The unpreconditioned matrix is highly ill-conditioned, with condition numbers of order $10^6$--$10^7$. The PC preconditioner reduces the condition number to $10^4$--$10^5$, whereas \RNys preconditioner consistently achieves lower values, around $10^2$--$10^3$. These results demonstrate that the RNys preconditioner is effective in improving the conditioning of the inner linear systems, even for relatively small values of $s$.

In more detail, Figure~\ref{fig:sketch_comparision_maxcut} shows the effect of the sketch size $s$, varied from $60$ to $200$, on the performance of the \name{}--RNys method for $\epsilon=10^{-4}$ and $10^{-5}$. The figure reports the primal feasibility, computational time, total number of Newton IT, and condition number. The primal feasibility remains consistently small over the entire range of sketch sizes, with slightly better primal feasibility values for $\epsilon=10^{-5}$. The computational time exhibits a slight increase as the sketch size increases for both values of $\epsilon$. The total number of Newton IT remains nearly unchanged with the sketch size, while $\epsilon=10^{-5}$ consistently requires more iterations than $\epsilon=10^{-4}$. The condition number decreases substantially as the sketch size increases for both values of $\epsilon$, indicating improved conditioning with larger sketches. Overall, the results indicate that \name{}--RNys maintains stable performance across the considered sketch sizes, with $\epsilon=10^{-4}$ providing a favorable computational trade-off.

\begin{figure}[ht]
    \centering
    \begin{subfigure}[b]{0.24\linewidth}
        \centering
        \includegraphics[width=\linewidth]{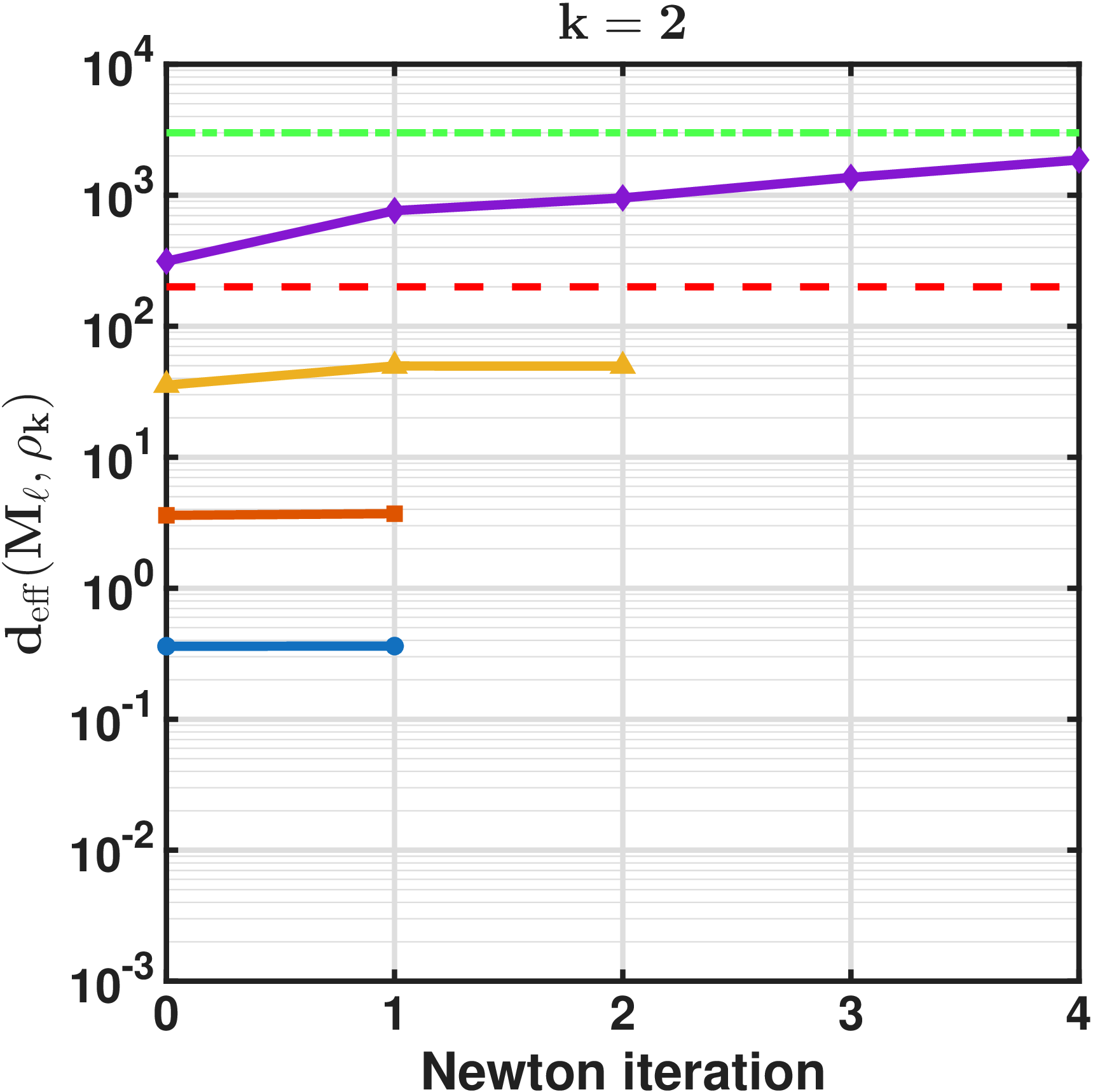}
        \caption{Original problem}
        \label{fig:deff1_second}
    \end{subfigure}
    \begin{subfigure}[b]{0.24\linewidth}
        \centering
        \includegraphics[width=\linewidth]{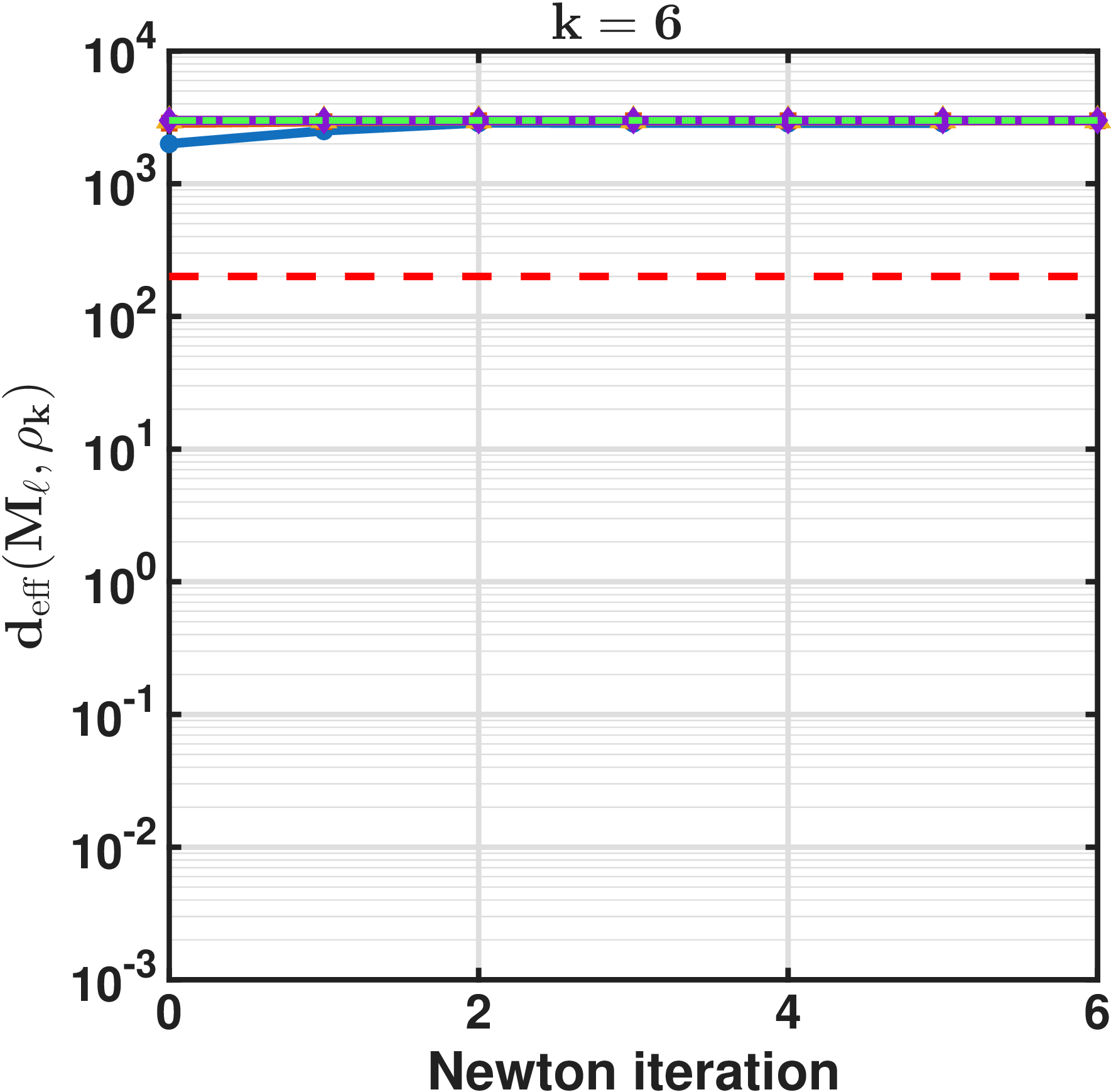}
        \caption{Original problem}
        \label{fig:deff1_last}
    \end{subfigure}
    \begin{subfigure}[b]{0.24\linewidth}
        \centering
        \includegraphics[width=\linewidth]{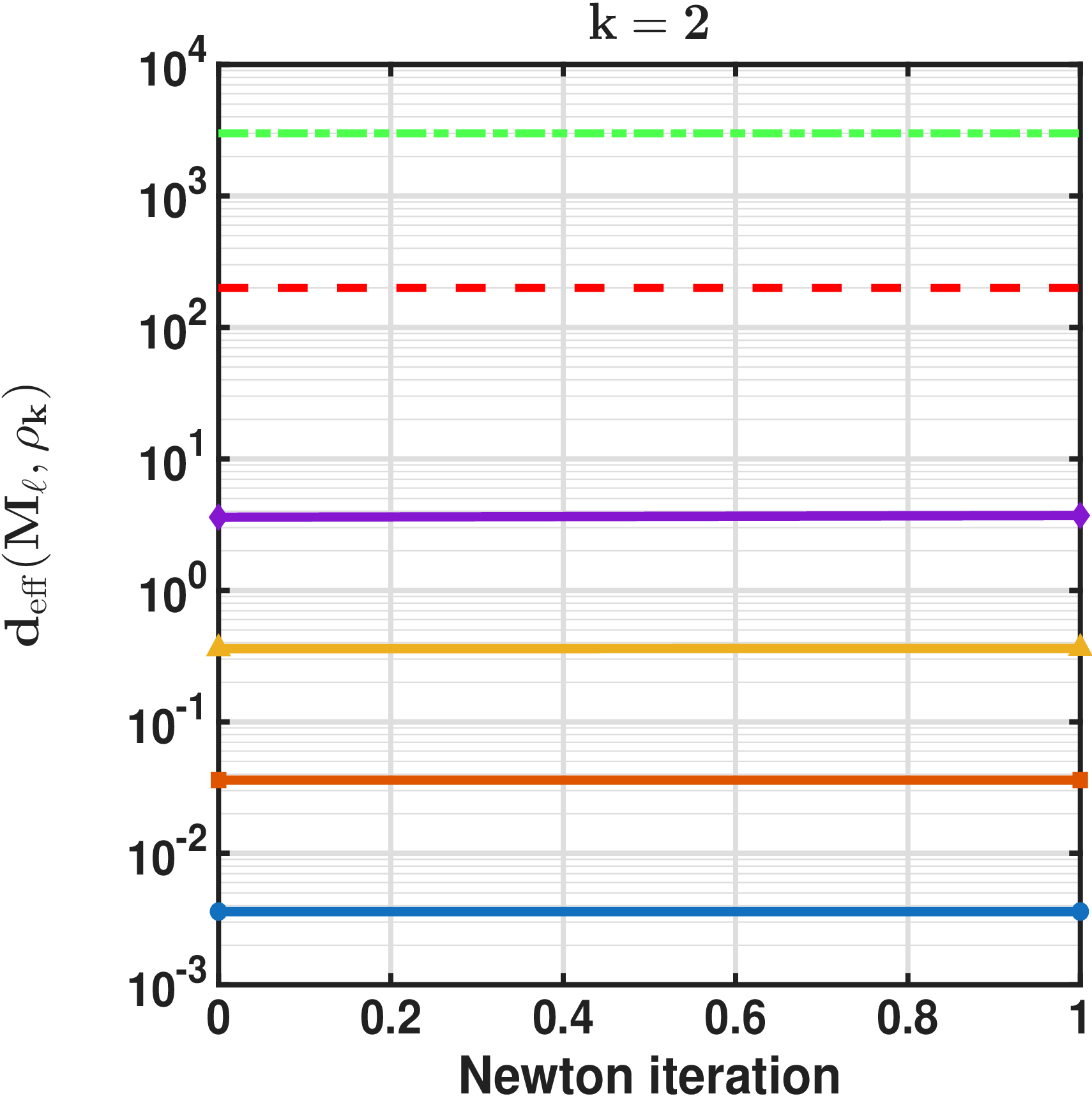}
        \caption{Scale=1000}
        \label{fig:deff1000_second}
    \end{subfigure}
    \begin{subfigure}[b]{0.24\linewidth}
        \centering
        \includegraphics[width=\linewidth]{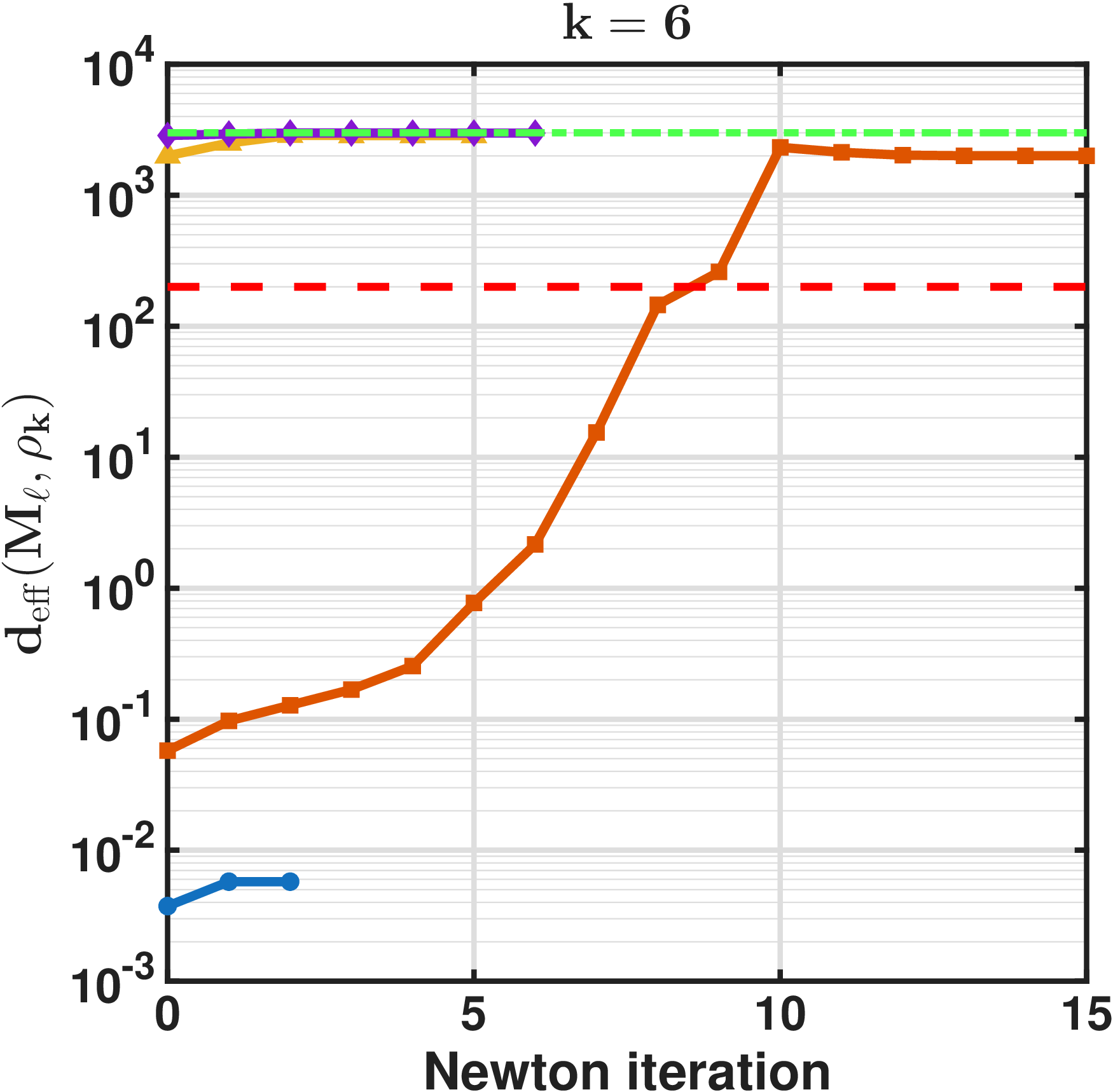}
        \caption{Scale=1000}
        \label{fig:deff1000_last}
    \end{subfigure}
    \begin{subfigure}[b]{0.315\linewidth}
        \centering
        \includegraphics[width=\linewidth]{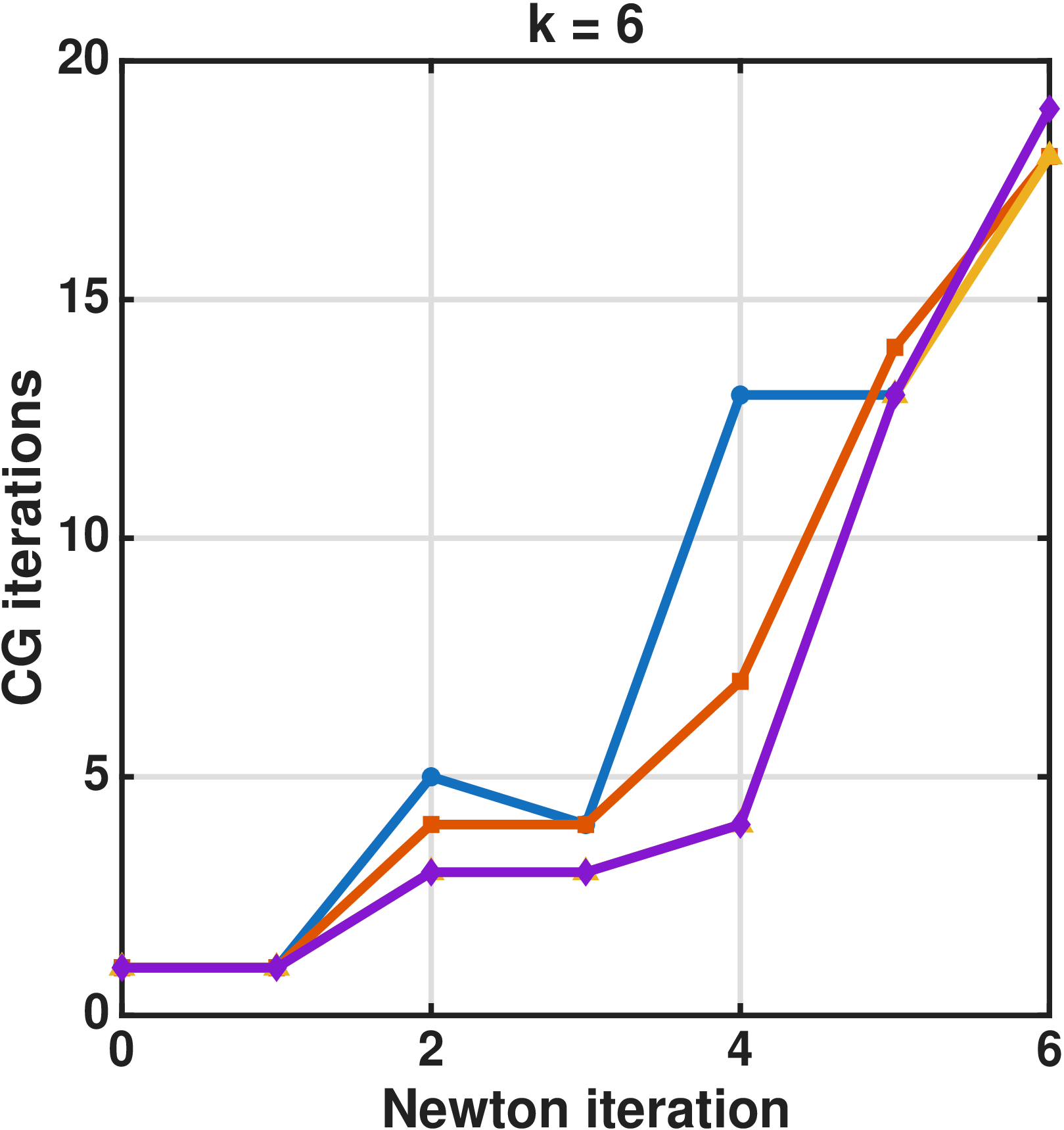}
        \caption{Original problem}
        \label{fig:cg1_last}
    \end{subfigure}
    \begin{subfigure}[b]{0.32\linewidth}
        \centering
        \includegraphics[width=\linewidth]{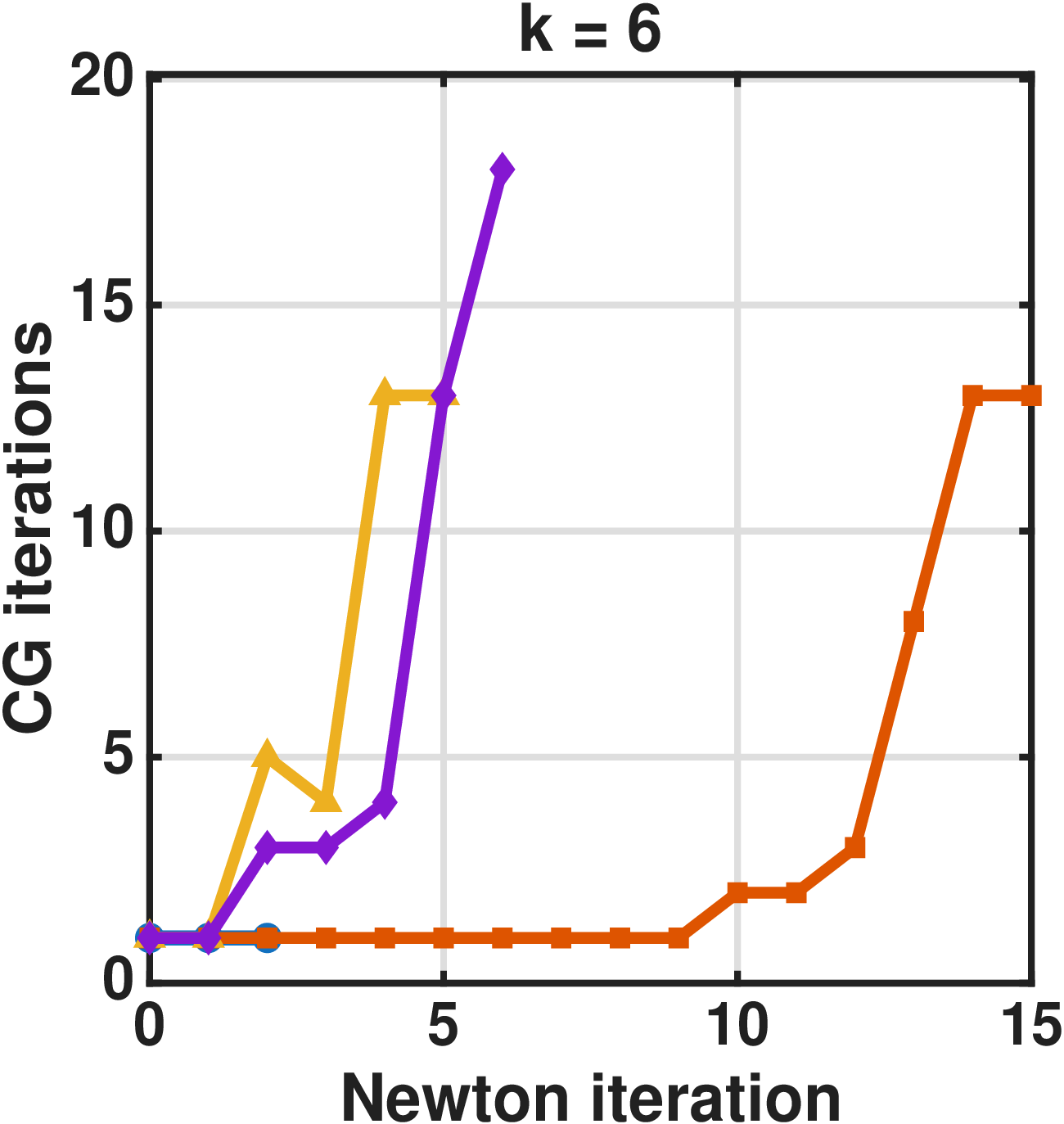}
        \caption{Scale=1000}
        \label{fig:cg1000}
    \end{subfigure}
    \raisebox{35mm}{%
\begin{minipage}{0.14\linewidth}
    \centering
    \includegraphics[width=\linewidth]{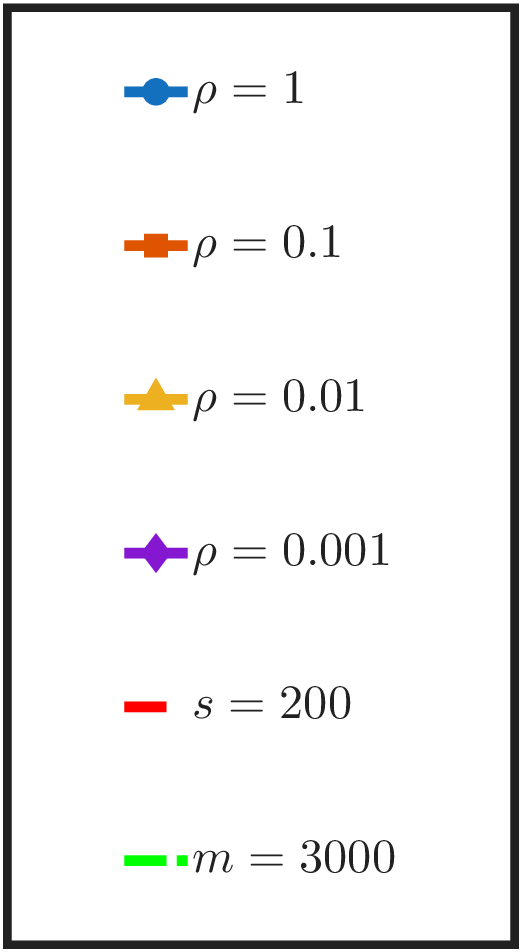}
\end{minipage}%
}
    \caption{Effect of scaling on the effective dimension and CG iterations for varying $\rho_k$. }
    \label{fig:scale}
\end{figure}

In our numerical experience, the effective dimension of the original problem is close to the matrix dimension, especially in the last IP iteration, making it substantially larger than the chosen sketch size (see Section~\ref{subsec:RNys-\name{}}). This is mainly due to the fact that  the  minimum eigenvalue
of $M_{k,\ell}$ is very large relative to $\rho_k$, particularly for small $\rho_k$, as it depends  on the square of eigenvalues of $S_{k,\ell}^{-1}$.
To reduce the effective dimension and make randomized sketching more effective with a small sketch size, we therefore introduce an appropriate scaling of the problem to reduce the magnitude of the minimum eigenvalues.  Then we investigate the resulting effective dimension and the convergence behavior of PCG under different scaling factors. We consider the test problem \texttt{G48} to investigate the effect of the effective dimension $d_{\mathrm{eff}}(M_{\rho,k,\ell})$ on the convergence of the PCG method.
We scale the equality constraints by a common factor $\mathrm{scale}>0$, that is we replace $A_i$ and $b$ by
\(
\check{A}_i=\frac{1}{\mathrm{scale}}A_i,
~
\check{b}=\frac{1}{\mathrm{scale}}b,
\)
while keeping the cost matrix $C$ unchanged. This scaling leaves the feasible set unchanged and gives
\(
\check{M}_{k,\ell}=
\frac{1}{\mathrm{scale}^{2}}M_{k,\ell}
\)
(we use $\check{\ }$ since $\widetilde M_{k,\ell}$ denotes the \Nys\   approximation in \eqref{eq:nystrom}).
We consider $\mathrm{scale}=1000$ and original problem ($\mathrm{scale}=1$) with fixed
$\rho_k=1,0.1,0.01,0.001$.

Figure~\ref{fig:scale} reports the effective dimension at the second and last outer iterations, together with the CG iteration count at the last outer iteration. For the original problem, the effective dimension is already substantial at the
second outer iteration and approaches the matrix dimension $m=3000$ at the
last outer iteration for all considered values of $\rho_k$. In contrast, scaling
the equality constraints substantially reduces the effective dimension,
particularly for larger $\rho_k$, although it may increase as the outer iterations
progress. This highlights the dependence of $d_{\mathrm{eff}}(M_{\rho,k,\ell})$ on
both the scaling factor and the regularization parameter $\rho_k$.

The corresponding CG iteration counts at the last outer iteration also exhibit
a clear dependence on $\rho_k$. For $\mathrm{scale}=1000$, PCG converges in only a
few iterations for $\rho_k=1$, while the iteration count increases as $\rho_k$
decreases, reaching approximately $13$--$18$ iterations for the smaller values
of $\rho_k$. Thus, a smaller effective dimension generally facilitates the use of
a small sketch, although $d_{\mathrm{eff}}(M_{\rho,k,\ell})$ alone does not fully
determine the PCG convergence. Nevertheless, the \RNys preconditioner achieves
convergence with a sketch size $s=200$, even when
$d_{\mathrm{eff}}(M_{\rho,k,\ell})$ is comparable to the matrix dimension $m$.
Overall, the results indicate that a sketch size substantially smaller than the
effective dimension can still produce a useful preconditioner, with the
resulting PCG convergence depending on both $d_{\mathrm{eff}}(M_{\rho,k,\ell})$
and $\rho_k$.

\subsection{Matrix Completion Problem}\label{subsec:mc}

We consider large and sparse SDPs arising from the matrix completion problem, i.e., the recovery of
a low-rank matrix $B\in\mathbb{R}^{n_1\times n_2}$ from a sample of its entries $B_{s,t}$,
$(s,t)\in\Omega_{\mathrm{obs}}$ \cite{CandesRecht2009}. Its SDP relaxation reads \cite{MC2010}
\begin{equation}\label{sdp_mc}
\min_{\bar X,W_1,W_2}\ \tfrac12\big(\mathrm{tr}(W_1)+\mathrm{tr}(W_2)\big)
\quad\text{s.t.}\quad
X:=\begin{bmatrix} W_1 & \bar X\\ \bar X^T & W_2\end{bmatrix}\succeq0,\qquad
\bar X_{s,t}=B_{s,t},\ (s,t)\in\Omega_{\mathrm{obs}},
\end{equation}
with unknowns $\bar X\in\mathbb{R}^{n_1\times n_2}$, $W_1\in\mathbb{SR}^{n_1\times n_1}$ and
$W_2\in\mathbb{SR}^{n_2\times n_2}$. Problem \eqref{sdp_mc} is of the form \eqref{sdp_primal} with
$n=n_1+n_2$, $m=|\Omega_{\mathrm{obs}}|$, $C=\frac12 I_n$ and, enumerating the observed pairs so that
$b_i=B_{s,t}$, $i=1,\ldots,m$,
\begin{equation}\label{Aimc}
A_i=\frac12\begin{bmatrix} 0 & \Theta^{st}\\ (\Theta^{st})^T & 0\end{bmatrix},
\qquad \Theta^{st}=\bm e_s\bm e_t^T\in\mathbb{R}^{n_1\times n_2},
\end{equation}
where $\bm e_s\in\mathbb{R}^{n_1}$ and $\bm e_t\in\mathbb{R}^{n_2}$ are canonical basis vectors.
The block $\bar X$ of the computed $X$ approximates $B$, and $B$ is considered recovered when the
relative error $\epsilon_B=\|\bar X-B\|_F/\|B\|_F$ satisfies $\epsilon_B\le10^{-3}$.

\subsubsection{Randomly generated problems}
Following \cite{CandesRecht2009} and letting $\hat n = n_1 = n_2$,  we generate a rank-$r$ matrix
$B \in \mathbb{R}^{\hat{n}\times\hat{n}}$ as
$
B = B_L B_R^{T},
$
where $B_L,B_R \in \mathbb{R}^{\hat{n}\times r}$ and their entries are
independently and identically distributed according to the standard
Gaussian distribution.
The set of observed entries ($\Omega_{\mathrm{obs}}$), is generated by uniformly sampling $m$
entries from $B$ where $m$ is chosen as
\(
m = 4r(2\hat{n}-r),
\)
which corresponds to four times the degrees of freedom of the manifold
of rank-$r$ matrices. Throughout the experiments, the rank is selected as
\(
r = \hat{n}/100.
\)

Varying $\hat n$, we generated 4 matrix completion problems which have been reformulated as an equivalent SDP problem using (\ref{sdp_mc}).
The dimensions of the resulting SDP test problems ($n = 2 \hat n$) denoted by MC1-MC4, are reported in Table~\ref{tab:SDP:MC:dim}.

\begin{table}[ht]
    \centering
    \begin{tabular}{ccccc}
    \toprule
  \tt{Test} & $r$ & $n$&  $m$  & $s$  \\
         \midrule
  MC1    &4& $800$ &  $12736$ &$400$  \\
   MC2   & 5&  $1000$ &$19900$  &$800$ \\
  MC3    &6& $1200$ & $ 28656$ &$1146$ \\
   MC4    &7& $1400$ & $39904$ &$1170$ \\
         \bottomrule
    \end{tabular}
    \caption{Problem metrics.}
    \label{tab:SDP:MC:dim}
\end{table}

The table also contains the value of the sketch size used in the \RNys{}  preconditioner.
For  MC1-MC4, we choose the sketch size $s$ in the range around $0.03m$--$0.04m$ for all test cases, which is significantly smaller than $m$ while consistently providing the best overall performance.
Moreover, we set $\epsilon = 10^{-4},$ $\sigma=\nu=0.1,$ $\mu_0=1,$ $\delta_0=0.01$ (i.e., $\rho_k=0.01\, \mathrm{constant})$ and PCG tolerance $\vartheta_{k,\ell}=10^{-3}$  for test problems MC1-MC4.
In the experiments, we set the MATLAB random generator \texttt{rng(`default')} and \texttt{rng(1)}.

\begin{table}[ht]
\centering
\caption{Comparison of the proposed \name{}--RNys method, \name{}-PC, and
\namei{}--PC for the randomly generated instances of the matrix completion problem.}
\label{tab:MC_Comparision}
\renewcommand{\arraystretch}{1.2}
\setlength{\tabcolsep}{5pt}
\resizebox{16cm}{!}{
\begin{tabular}{lclccccc}
\toprule
\textbf{Test} & $n$ & \textbf{Method} &
\textbf{Total Newton IT} &
\textbf{Avg. CG IT} &
\textbf{Total Time (s)} &
$\|\mathcal A(X)-b\|_2$ &
$\bm{\epsilon}_B$ \\
\midrule

\multirow{3}{*}{MC1}&\multirow{3}{*}{800}
& \namei{}--PC
& 68 & 19.3 & $5.693\mathrm{e}{+02}$
& $4.543\mathrm{e}{-03}$ & $9.4720\mathrm{e}{-04}$\\[1ex]

&& \name{}-PC
& 69 & 20.2 & $5.777\mathrm{e}{+02}$
& $8.289\mathrm{e}{-03}$ & $9.096\mathrm{e}{-04}$\\[1ex]

&& \name{}--RNys
& 68 & 20.6 & $3.724\mathrm{e}{+02}$
& $3.131\mathrm{e}{-03}$ & $8.774\mathrm{e}{-04}$\\[1ex]

\midrule

\multirow{3}{*}{MC2}&\multirow{3}{*}{1000}
& \namei{}--PC
& 65 & 14.9 & $1.328\mathrm{e}{+03}$
& $8.578\mathrm{e}{-04}$ & $6.143\mathrm{e}{-05}$\\[1ex]

&& \name{}-PC
& 65 & 14.4 & $1.337\mathrm{e}{+03}$
& $9.058\mathrm{e}{-04}$ & $6.089\mathrm{e}{-05}$\\[1ex]

&& \name{}--RNys
& 65 & 13.8 & $8.450\mathrm{e}{+02}$
& $1.937\mathrm{e}{-04}$ & $5.596\mathrm{e}{-05}$\\[1ex]

\midrule

\multirow{3}{*}{MC3}&\multirow{3}{*}{1200}
& \namei{}--PC
& 61 & 13.4 & $2.785\mathrm{e}{+03}$
& $5.565\mathrm{e}{-04}$ & $2.908\mathrm{e}{-05}$\\[1ex]

&& \name{}-PC
& 61 & 12.1 & $2.838\mathrm{e}{+03}$
& $7.190\mathrm{e}{-04}$ & $2.908\mathrm{e}{-05}$\\[1ex]

&& \name{}--RNys
& 60 & 12.3 & $1.618\mathrm{e}{+03}$
& $1.650\mathrm{e}{-04}$ & $2.745\mathrm{e}{-05}$\\[1ex]

\midrule

\multirow{3}{*}{MC4}&\multirow{3}{*}{1400}
& \namei{}--PC
& 59 & 11.0 & $5.387\mathrm{e}{+03}$
& $2.054\mathrm{e}{-04}$ & $1.421\mathrm{e}{-05}$\\[1ex]

&& \name{}-PC
& 61 & 13.2 & $5.743\mathrm{e}{+03}$
& $8.646\mathrm{e}{-05}$ & $1.422\mathrm{e}{-05}$\\[1ex]

&& \name{}--RNys
& 52 & 14.6 & $2.464\mathrm{e}{+03}$
& $3.512\mathrm{e}{-06}$ & $1.417\mathrm{e}{-05}$\\[1ex]

\bottomrule
\end{tabular}
}
\end{table}

The results in Table~\ref{tab:MC_Comparision} demonstrate the computational advantage of the proposed \name{}--RNys method, particularly as the problem size increases. For MC1--MC4, \name{}--RNys consistently requires less CPU time than both \name{}--PC and \namei{}--PC. Compared with the faster of the two competing methods for each test problem, the proposed method reduces the CPU time by approximately $35$--$54\%$.  This significant reduction in computational time highlights the scalability of the RNys preconditioner for larger matrix completion problems.

The \name{}--RNys method requires no more Newton iterations than the competing methods for all test problems, and fewer for the larger problems MC3 and MC4, while maintaining competitive CG iteration counts and comparable solution accuracy. For the larger problems MC3 and MC4, we also tested a smaller sketch size for instance $s=800$, which achieved comparable accuracy with the reported sketch size $s$ with a slight reduction in the total number of CG iterations. The recovered matrices also exhibit small overall solution errors and the desired ranks, confirming the quality of the computed solutions. Overall, \name{}--RNys provides a favorable balance between computational efficiency and accuracy, with greater CPU-time savings for larger problems.

\subsubsection{Real-world application: the Movielens dataset}
To assess the performance of the proposed algorithms on a real-world matrix completion problem, we consider the MovieLens $100\mathrm{K}$ dataset collected by GroupLens Research \cite{harper2015movielens}. The dataset contains $943$ users and $1682$ movies, for a total of approximately $100,000$ ratings on an integer scale from $1$ to $5$. Rather than using the complete user--movie rating matrix, we extract a smaller submatrix consisting of the users and movies with the largest numbers of available ratings. Each user has rated at least $20$ movies and only about $5\%$ of the entries are known, and their distribution is highly non-uniform.

Let $R\in\mathbb{R}^{n_1\times n_2}$
denote the selected user--movie rating matrix, where $n_1$ and $n_2$
represent the numbers of selected users and movies, respectively. In our
experiments, we select the $n_1=235$ users and $n_2=420$ movies having the
largest numbers of observed ratings in the training set
and scaled and centered the observed ratings in $\Omega_{\text{obs}}$.
\footnote{Since users have different rating scales, with individual mean ratings ranging from $1.5$ to $4.9$, following \cite{Koren2009, Sarwar2001}, we remove user-specific bias by centering each rating around the corresponding user mean
\(
\bar r_i
=
\frac{1}{|\Omega_i|}
\sum_{j:(i,j)\in\Omega_{\mathrm{obs}}} R_{ij},
\quad
\widetilde R_{ij}=R_{ij}-\bar r_i,
\)
where $\Omega_i=\{j:(i,j)\in\Omega_{\mathrm{obs}}\}$.
We then normalize the centered ratings by
\(
\gamma
=
\max_{(i,j)\in\Omega_{\mathrm{obs}}}
|\widetilde R_{ij}|,
~
R^{\mathrm{n}}_{ij}
=
\frac{\widetilde R_{ij}}{\gamma},
\)
so that the observed data lie in $[-1,1]$. After solving the matrix completion problem, the
computed solution $\bar{X}^{\star}$ is transformed back to the original rating scale according to
\(
\widehat R_{ij}
=
\gamma \bar{X}^{\star}_{ij}+\bar r_i.
\)}

 In our experiments, $80\%$ of the ratings are used as the training set, while the remaining $20\%$ are held out as the test set and kept hidden during computation.
Hence, the reconstruction accuracy is evaluated exclusively on the test entries using the Root Mean Square Error (RMSE) $\mathrm{RMSE}_T=\big(|\Omega_T|^{-1}\sum_{(i,j)\in\Omega_T}(R_{ij}-\widehat R_{ij})^2\big)^{1/2}$, where $|\Omega_T|$ is the cardinality of the test set and $\widehat R$ is the reconstructed matrix.

With the chosen values of $n_1=235$ and $n_2=420$, the total number of possible user--movie pairs is $n_1n_2=98700$. The training and test sets contain $|\Omega_{\mathrm{obs}}|=32846$ and $|\Omega_T|=5768$ observed ratings, corresponding to approximately $33.3\%$ and $5.8\%$ of the $n_1\times n_2$ user--movie pairs, respectively.
In the reported experiments, we use $\epsilon=10^{-3},$ $\mu_0=1,$ $\sigma=\nu=0.1$, $\delta_0=0.01$ (i.e. $\rho_k=0.01$), and  PCG tolerance $\vartheta_{k,\ell}=10^{-3}$. Regarding the preconditioners, we set $s=0.04m$ for the \RNys preconditioner and selected $q=0.1m$ columns for the PC preconditioner.

Table~\ref{tab:movielens_results} compares the performance of the three
methods on the MovieLens 100K dataset. All three methods achieve nearly identical test RMSE values and the recovered matrix has a numerical rank of $144$ under the relative singular-value criterion $\sigma_i/\sigma_1>10^{-4}$, demonstrating comparable solution accuracy. Although \name{}--RNys requires more Newton iterations than \name{}--PC  and \namei{}--PC, it achieves the lowest average number of CG iterations and the lowest average computational time per Newton step. Notably, its average time per Newton step is approximately half that of the two PC-based approaches, making \name{}--RNys about 1.6--1.8 times faster than the other two methods while maintaining the same solution quality.

\begin{table}[ht]
\centering
\caption{Performance comparison on the MovieLens 100K dataset.}
\label{tab:movielens_results}
\begin{tabular}{lcccc}
\toprule
\textbf{Method}
& \textbf{Total Newton IT}
& \textbf{Avg. CG IT}
& \textbf{Test RMSE}
& \textbf{Total Time (s)}
\\
\midrule
\namei{}--PC     & 38 & 36.6 & 0.95 & $ 2.41\mathrm{e}{+03}$\\
\name{}--PC   & 33 & 41.8 & 0.95 & $ 2.13\mathrm{e}{+03}$ \\
\name{}--RNys & 41 & 32.0 & 0.95  & $1.35\mathrm{e}{+03}$ \\
\bottomrule
\end{tabular}
\end{table}

\section{Conclusions}\label{sec:conclusion}
In this paper, we proposed the \name{}--RNys method for solving large-scale SDP problems. The proposed approach exploits the reduced normal-equation formulation of the dual barrier method, which avoids explicitly forming and storing the primal matrix and instead requires the solution of a sequence of regularized linear systems involving the coefficient matrix $M_{k,\ell}+\rho_{k} I$. A \RNys approximation is employed to construct an efficient preconditioner for these systems, enabling the use of RNys--PCG iterations for computing the inexact Newton directions. 
We analyzed the convergence of the \name{} method and we derived probabilistic guarantees for the number of RNys-PCG iterations needed to achieve the prescribed inexact Newton residual tolerance at each Newton iteration of the \name{}-RNys algorithm.
Numerical experiments on max-cut and matrix completion problems demonstrate the effectiveness of the proposed approach. 

{\footnotesize
\subsection*{\footnotesize Ethics approval and consent to participate}
Not applicable.
\subsection*{\footnotesize Consent for publication}
Not applicable.
\subsection*{\footnotesize Funding}
{\footnotesize
The work of P.K., G.M. and M.P. was partially supported by INdAM-GNCS under the
project CUP  E53C25002010001.  The research of P.K. and M.P.  was  partially granted by the Italian Ministry of University and Research (MUR) through the PRIN 2022 ``MOLE: Manifold constrained Optimization and LEarning'',  code: 2022ZK5ME7 MUR D.D. financing decree n. 20428 of November 6th, 2024 (CUP B53C24006410006). }
\subsection*{\footnotesize Availability of data and materials}
The data presented in this work are available from the corresponding author upon request.

\subsection*{\footnotesize Competing interests}
The authors declare that they have no competing interests.
\subsection*{\footnotesize Authors' contributions}
All authors contributed equally to the writing of this article. All authors reviewed the manuscript.}

\subsection*{\footnotesize AI declaration}
{\footnotesize
The authors assume responsibility for all content of the present paper. The research direction, method, and approach to the theoretical analysis, including proofs, as well as the core numerical implementation of the proposed method, were developed by the authors without using any AI tool. Anthropic Claude was prompted to review the draft and check the correctness of the mathematical arguments. Claude was used to debug and optimize MATLAB code, run benchmarks and parameter studies, format figures and tables, translate the original Julia implementation of the randomized Nystr\"om preconditioner into MATLAB and align the pseudocodes with the actual implementation.} 

  \bibliography{Reference_nodoi}
 \bibliographystyle{abbrvnat}
\end{document}